\documentclass[a4paper]{amsart}

\usepackage{amscd,amsthm,amsfonts,amssymb,esint}
\usepackage{amsmath}
\usepackage[
    colorlinks=true,
    bookmarksopen=true,
    bookmarksopenlevel=2,
    bookmarksdepth=2
]{hyperref}
\usepackage{fullpage}
\usepackage[all]{xy}

    \newcommand{\BA}{{\mathbb {A}}} 
    \newcommand{\BC}{{\mathbb {C}}} 
     
    \newcommand{\BG}{{\mathbb {G}}}

    \newcommand{\BQ}{{\mathbb {Q}}} \newcommand{\BR}{{\mathbb {R}}}

     \newcommand{\BZ}{{\mathbb {Z}}}

     \newcommand{\CH}{{\mathcal {H}}}

    \newcommand{\CO}{{\mathcal {O}}} 
     
    \newcommand{\CS}{{\mathcal {S}}} 
    \newcommand{\CU}{{\mathcal {U}}}

     \newcommand{\RN}{{\mathrm {N}}}

    \newcommand{\RU}{{\mathrm {U}}}

    \newcommand{\fa}{{\mathfrak{a}}}

    \newcommand{\fg}{{\mathfrak{g}}} \newcommand{\fh}{{\mathfrak{h}}}
     
    \newcommand{\fk}{{\mathfrak{k}}} 
     
     \newcommand{\fp}{{\mathfrak{p}}}

     \newcommand{\fX}{{\mathfrak{X}}}

    \newcommand{\Ad}{{\mathrm{Ad}}}
    \newcommand{\ad}{{\mathrm{ad}}}

    \newcommand{\codim}{{\mathrm{codim}}}

    \newcommand{\End}{{\mathrm{End}}}

     \newcommand{\GL}{{\mathrm{GL}}}
    
    \newcommand{\Hom}{{\mathrm{Hom}}}
    
    \renewcommand{\Im}{{\mathrm{Im}}}

    \newcommand{\inv}{{\mathrm{inv}}}

    \newcommand{\ol}{\overline}
     \newcommand{\rank}{{\mathrm{rank}}}
     
    \newcommand{\pr}{{\mathrm{pr}}}
    
    \renewcommand{\Re}{{\mathrm{Re}}}

    \newcommand{\reg}{{\mathrm{reg}}}\newcommand{\Res}{{\mathrm{Res}}}

    \newcommand{\supp}{{\mathrm{supp}}}

    \newcommand{\SL}{{\mathrm{SL}}}
     
    \newcommand{\SO}{{\mathrm{SO}}}

    \newcommand{\tr}{{\mathrm{tr}}}

    \newcommand{\Vol}{{\mathrm{Vol}}}\newcommand{\vol}{{\mathrm{vol}}}

\newcommand{\matrixx}[4]{\begin{pmatrix}
#1 & #2 \\ #3 & #4
\end{pmatrix} }        

    \newcommand{\wt}{\widetilde}

    \newcommand{\pair}[1]{\langle {#1} \rangle}

    \newcommand{\norm}[1]{\|{#1}\|} 
    \newcommand{\ov}{\overline}
    
    \newcommand{\incl}{\hookrightarrow}
    \newcommand{\sk}{\medskip}
    \newcommand{\lra}{\longrightarrow}
    \newcommand{\ra}{\rightarrow} 
    \newcommand{\bs}{\backslash}
    
    \newcommand{\s}{\sk\noindent}

    \theoremstyle{plain}
    \newtheorem{thm}{Theorem}[section] \newtheorem{cor}[thm]{Corollary}
    \newtheorem{lem}[thm]{Lemma}  \newtheorem{prop}[thm]{Proposition}
    \newtheorem {conj}[thm]{Conjecture} \newtheorem{defn}[thm]{Definition}

\theoremstyle{remark} \newtheorem{remark}[thm]{Remark}
\theoremstyle{remark} 
\theoremstyle{remark} 

    \newcommand{\etale}{\'{e}tale~}
    \newcommand{\Kahler}{K\"{a}hler~}

    \numberwithin{equation}{section}

     \renewcommand{\Ad}{ {\mathrm{Ad}}}

     \newcommand{\coh}{ {\mathrm{coh}}}

\subjclass[2020]{Primary:11F55; Secondary: 14G40}

\keywords{Harmonic automorphic Green currents, secondary spherical
functions, heat kernels, relative trace
formula, arithmetic Gan-Gross-Prasad conjecture}

\begin{document}

\title{Automorphic Green Currents}

\begin{abstract}
We construct harmonic automorphic Green currents on
compact Shimura varieties associated with Hermitian
symmetric domains of arbitrary rank.
Our results may be viewed as a higher-rank analogue
of the work of Oda and Tsuzuki on automorphic Green
currents for certain symmetric pairs of relative
rank one.

Our construction is based on a family of secondary
spherical functions obtained via the Laplace transform
of the heat kernel on differential forms.
We establish their asymptotic behavior and the
meromorphic continuation of the associated
Poincar\'e series.

As an application, we establish a geometric expansion
of distributions associated with archimedean local
height pairings modulo coherent distributions.
In the setting of the arithmetic Gan-Gross-Prasad
conjecture for unitary groups, we reduce a semi-global
comparison of distributions to a local comparison
of orbital integrals.
\end{abstract}

\author{Li Cai}
\address[L.C.]{Academy for Multidisciplinary Studies\\
Beijing National Center for Applied Mathematics\\
Capital Normal University\\
Beijing, China}
\email{caili@cnu.edu.cn}

\author{Ye Tian}
\address[Y.T.]{Morningside Center of Mathematics\\ Chinese Academy of Sciences\\ Beijing, China}
 \email{ytian@math.ac.cn}

\author{Hang Yin}
\address[H.Y.]{Beijing International Center for Mathematical Research,
Peking University, Beijing, 100871, People's Republic of China}
\email{yinhang003@pku.edu.cn}

\maketitle

\tableofcontents


\section{Introduction}

\subsection{Automorphic Green currents}

Let $X$ be a compact K\"{a}hler manifold of complex dimension $n$. A regular harmonic Green current of the diagonal subvariety $\Delta X$ on $X^2$ 
is a current $g \in D^{n-1,n-1}(X^2)$, which is smooth on $X^2 \setminus \Delta X$ and satisfies
\[\partial\bar{\partial} g = \delta_{\Delta X} - \omega_{\Delta X}.\]
Here, $\omega_{\Delta X}$ is the harmonic form associated to $\Delta X$.  Such a Green current exists and is unique in a  suitable sense. 

This current gives the arithmetic intersection at archimedean places: 
for $Y,Z$ two disjoint analytic subsets of $X$, of codimension $p$, $q$
such that $p+q = n+1$,
\[\langle Y,Z \rangle = \int_{X^2} g \wedge \delta_{Y \times Z}.\]

We shall focus on the case $X = \Gamma \bs G / K$ is a compact Shimura variety. Here, $G$ is the real points of a
reductive group over $\BQ$, $K$ is a maximal compact subgroup of $G$ and $\Gamma$ is a neat arithmetic subgroup
of $G$.

It is natural to ask whether we can construct such
a Green current $g$ via Poincar\'e series.

The construction of automorphic Green functions via
Poincar\'e series has a long history.
For the classical case of Riemann surfaces, we refer
to \cite{Hej83}.
In \cite{OT03}, Oda and Tsuzuki developed a theory of
automorphic Green functions associated with secondary
spherical functions.
This construction was subsequently extended to
higher-codimensional cycles in
\cite{Tsu06,OT09}.

Based on these
works, we may expect a holomorphic family (called the secondary spherical functions in \cite{OT03,Tsu06,OT09})
\[m_s \in A^{n-1,n-1}\left(  (G^2-\Delta G \cdot K^2)/K^2 \right)^{\Delta G}\]
which are eigenfunctions under the Laplace operator and have singularities at $\Delta G \cdot K^2$ such that
\[g(x,y) = \wt{\lim_{s \ra \rho_0}} G_s(x,y), \quad G_s(x,y) =  \sum_{\gamma \in \Gamma} 
m_s\left(\gamma x, y\right).\]
Here, $\rho_0$ is a nonzero real number at which $G_s$
has a simple pole. Throughout this paper, we write
\[
\wt{\lim_{s\to\rho_0}}G_s
:=-i\lim_{s\to\rho_0}
\left(
G_s-\frac{2\rho_0\Res_{s=\rho_0}G_s}{s^2-\rho_0^2}
\right).
\]

An important feature of the symmetric pairs considered
in these works is that they are of relative rank one.
Consequently, the eigenvalue equation for the secondary
spherical function $m_s$ can be reduced to a system of ODEs.
The prescribed singularity and the decay at infinity for $m_s$
can then be studied by the theory of ODEs, especially the theory of regular singular points. In general, the study of $m_s$ is reduced to that of certain elliptic PDE of second order which is much more difficult.

Our idea is not to solve the equation associated to $m_s$ for each single $s$ but to solve the equations for the whole family $m_s$.

Precisely, we construct the entire family of
secondary spherical functions by taking the Laplace
transform of the heat kernel on differential forms.
This allows us to study both the singularity along
the diagonal and the decay at infinity by means of
heat kernel estimates, without an explicit computation
of the radial part of the Laplace operator. Our main results are
Theorem \ref{thm-main-local} and \ref{thm-main-global}.

For a connected Riemannian manifold $M$, a vector bundle $E$ and a Laplace operator on $E$, denote by $k_t^M$ the heat kernel for $(M,E)$ (if
it exists). We have the following basic results.
\begin{itemize}
	\item  (\cite[Donnelly]{Don79}, see also Theorem \ref{estimate} and \ref{thm-heat-global}) 
		Assume $M$ admits a discrete group $\Gamma$ of isometries with compact quotient $X = \Gamma \bs M$. Then the heat kernel
		$k_t^M$ exists. Moreover, the heat kernel on $X$ can be constructed via the Poincare series of the heat kernel 
		on $M$:
		\[k_t^X(x,y) = \sum_{\gamma \in \Gamma} k_t^{M}\left(\gamma x, y\right).\]
		Although only the scalar Laplacian is considered in
\cite{Don79}, the argument extends to generalized
Laplacians on homogeneous vector bundles in our setting. Precisely, based on the condition that $X$ is compact, 
		the strategy of \cite{Don79} is to construct an approximation of the heat kernel with $x$ closed to $y$, 
		and give a Gaussian-type estimation that is uniform in $x$ and $y$ for fixed $t$. 
		 The Gaussian bound then allows us to do summation in $\Gamma$.
	\item  (\cite[Hein]{Hei01}, see also Theorem \ref{thm-hein}) 
 The harmonic Green current for any compact K\"{a}hler manifold $X$ can be constructed via the Laplace transform of the heat kernel.  Precisely, if we denote by
		$k_t^X$ the heat kernel for a compact \Kahler manifold $X$ with $E$ the exterior algebra of the complexified cotangent bundle of $X$, then 
		\[g =  -iL(\Lambda (k_t^X - k_\infty^X))(0)\]
		is the harmonic Green current on $X^2$ for $\Delta X$. Here, $L$ denotes the Laplace transform 
		\[(Lf)(s) = \int_0^\infty f(t)e^{-ts} dt\]
		and $\Lambda$ is the adjoint of the Lefschetz operator on $X^2$.
\end{itemize}

Based on the above two results, it is natural to consider
\[m_s =  L(\Lambda k_t^{G/K})(s^2 - \rho_0^2)\]
and the Poincare series
\[G_s(x,y) = \sum_{\gamma \in \Gamma} m_s\left( x^{-1} \gamma y \right).\]
Formally, we have
\[G_s = L(\Lambda k_t^X)(s^2-\rho_0^2) = L(\Lambda(k_t^X - k_\infty^X))(s^2-\rho_0^2) + \frac{\Lambda k_\infty^X}{s^2-\rho_0^2}.\]
Thus, by the above result of Hein, removing the contribution
of the harmonic forms gives
\[
  G=\wt{\lim_{s\to\rho_0}}G_s
   =-iL(\Lambda(k_t^X-k_\infty^X))(0),
\]
which is a harmonic Green current for $\Delta X$.

The above formal consideration leads to several analytic problems.

The short-distance behavior of $m_s$ follows from the
short-time asymptotic expansion of the heat kernel,
in particular, its leading term.
To study the long-distance behavior of $m_s$, we need
a Gaussian bound for the heat kernel valid for all
$t>0$.

For scalar heat kernels, Grigor'yan
\cite[Theorem 3.1]{Gri97} derived off-diagonal Gaussian
bounds from on-diagonal estimates.
In Theorem~\ref{Gauss-bound}, we establish an analogue
of his result for generalized Laplacians on homogeneous
Riemannian manifolds.
For Gaussian bounds for heat kernels on differential
forms, see also \cite{CZ07,Dev14}.

In our setting, the on-diagonal estimate for $0<t\leqslant 1$
follows from the short-time asymptotic expansion of the
heat kernel, while that for $t\geqslant 1$ follows from
the fact that $\tr(k_t(x,x))$ is non-increasing in $t$.
Applying Theorem~\ref{Gauss-bound}, we obtain the
following Gaussian bound (Theorem~\ref{Gauss-bound3}).
For any $C>4$, there exists a constant $A>0$ such that
\[
  |k_t^{G/K}(x,y)|
  \leqslant A\max\{t^{-n},1\}
  \exp\left(-\frac{d(x,y)^2}{Ct}\right)
\]
for all $t>0$ and $x,y\in G/K$.

This estimate guarantees the absolute convergence of
the Laplace transform defining $m_s$ off the diagonal
for $\sigma=\Re(s^2-\rho_0^2)>0$.
Moreover, it yields the desired long-distance behavior
of $m_s$ (Theorem~\ref{thm-main-local}).
Precisely, for any $\varepsilon>0$ and $0<B<1$,
we have
\[
  \norm{m_s(a_u)}
  \ll_{\varepsilon,B}
  \frac{1}{\sigma}
  \exp\left(-B\sqrt{\sigma}\norm{u}\right),
  \qquad \norm{u}\geqslant\varepsilon.
\]

Globally, the exponential decay of $m_s$ ensures the
absolute convergence of the Poincar\'e series $G_s$
off the diagonal for $\sigma$ sufficiently large.
The meromorphic continuation of $G_s$ is obtained
by the spectral method (Theorem~\ref{meromorphic estimate}).

For our later application to the relative trace formula,
we need a spectral expansion with good convergence
properties.
To this end, we introduce the differential operator
\[
  \delta_{s_1,j}
  = \sum_{k=1}^j
  \frac{(s_1^2-s^2)^{k-1}}{(k-1)!}
  \left(\frac{1}{2s}\frac{d}{ds}\right)^{k-1}
\]
and consider the difference
\[
  G_{s_1}-\delta_{s_1,j}G_{s_2}.
\]
Here, $\delta_{s_1,j}$ acts on $G_s$ and is evaluated
at $s=s_2$.
Thus, $G_{s_1}-\delta_{s_1,j}G_{s_2}$ is precisely
the remainder of the Taylor expansion of $G_s$
in the variable $s^2$ around $s_2^2$.

This improves the decay of the spectral coefficients
from $O(\lambda^{-1})$ to $O(\lambda^{-j-1})$,
where $\lambda$ denotes the Laplacian eigenvalue.
For $j\geqslant n$, the resulting spectral expansion
converges absolutely and locally uniformly away from
the poles, by a Weyl-type estimate
(Corollary~\ref{weighted sum}).

\subsection{Geometric expansion of archimedean local heights}

One advantage of the above construction is that the
Green currents on different arithmetic quotients
are obtained from the same family of differential
forms on the Hermitian symmetric domain.
This feature is particularly useful in the relative
trace formula (RTF) approach to arithmetic intersection
problems, where one would like to express archimedean
local heights in terms of orbital integrals.

The RTF approach is a method, introduced by Jacquet, to study period integrals. 
It has many important results, including the recent proof of the Gan-Gross-Prasad (GGP) conjecture for unitary 
groups \cite{BPLZZ,BPCZ22}. 

W. Zhang \cite{Zha12} pioneered the application of
the RTF approach to the study of heights of special
cycles on Shimura varieties. Recent breakthroughs in this area include
the proof of the so-called arithmetic fundamental lemma for the arithmetic GGP (AGGP) conjecture \cite{Zha21,MZ21}. 

However, the archimedean theory in the arithmetic situation, 
the so-called archimedean arithmetic smooth matching, remains a challenge \cite{Zha18}. It involves two parts:
\begin{itemize}
	\item globally,  the geometric expansion of distributions for archimedean local heights;
	\item locally,  the comparison of local orbital integrals on real spherical varieties.
\end{itemize}
In this paper, we address the global problem in a more general setting.

Let $G$ be an anisotropic reductive group over $\BQ$
and let $H_1,H_2$ be two reductive subgroups of $G$.
Consider a triple of Shimura varieties $(X,Y_1,Y_2)$
associated with $(G,H_1,H_2)$ as in Section \ref{sec-dist-height}.
We view $Y_1$ and $Y_2$ as cycles on $X$ and assume
that
\[
  \dim X+1=\codim(Y_1,X)+\codim(Y_2,X).
\]

Suppressing the level structure and the normalization
factors, we consider the following distribution 
\[H(f) = \langle R(f)Y_{1},Y_{2} \rangle_{g} = \int_{X^2} g \wedge \delta_{R(f)Y_{1} \times Y_{2}}, \quad f \in \CS^0.\]
Here, $\CS^0$ is a subspace of the Schwartz space $\CS = \CS(G(\BA_f))$ defined by
certain support conditions.
In particular, we require that the Hecke translate
of $Y_1$ associated with each double coset in the
support of $f$ be disjoint from $Y_2$. Here, $g=(g_U)_U$ is a family of harmonic Green currents for the diagonal cycles
satisfying \eqref{trace-comp}. A distribution on $\CS^0$ is
called coherent if it admits a spectral expansion where only  $H_1$-distinguished or $H_2$-distinguished representations occur. 
Then the class of $H$ in $\CS^{0,*}/\CS^{0,*,\coh}$
is independent of the choice of the family of harmonic
Green currents satisfying \eqref{trace-comp}.

As an application of our construction of automorphic
Green currents, we obtain a geometric expansion of
$H$ modulo coherent distributions
(Theorem~\ref{thm-RTF-geo}).

More precisely, under the assumptions of Section \ref{sec-dist-height},
there exists a multiplicity function
\[
  m\in C^\infty(G(\BR)-U_\infty)
\]
with compact support in $G(\BR)$ such that
\[
  H=\sum_{\gamma\in H_1(\BQ)\bs G(\BQ)/H_2(\BQ)}
  \CO(\gamma,m\otimes\cdot)
  \quad\text{in}\quad
  \CS^{0,*}/\CS^{0,*,\coh}.
\]
Here, $U_\infty$ is a maximal compact subgroup of
$G(\BR)$ and $\CO(\gamma,m\otimes f)$ denotes the
orbital integral associated with the double coset
of $\gamma$. 

We emphasize that the multiplicity function $m$ is independent of the level structure of the Shimura variety.

We briefly explain the idea of the proof.
For $\Re(s^2-\rho_0^2)$ sufficiently large, the
absolute convergence of the Poincar\'e series $G_s$
allows us to unfold its integral over the two cycles.
The difficulty is to obtain a geometric expansion
after taking the regularized value at $s=\rho_0$,
where the absolute convergence of the original
Poincar\'e series is no longer guaranteed. 

For this purpose, we make use of the differential
operator $\delta_{s_1,j}$ introduced above.
Fix a sufficiently large real number $s_2$ and an
integer $j\geqslant n$.
We decompose the Green current as
\[
  G=G_0+G_\infty+G_{\mathrm{diff}},
\]
where
\[
  G_{\mathrm{diff}}
  =\wt{\lim_{s\ra\rho_0}}
  \left(G_s-\delta_{s,j}G_{s_2}\right).
\]
Using a smooth cutoff function, we write
\[
  -i\delta_{\rho_0,j}m_{s_2}=m_0+m_\infty,
\]
where $m_0$ is supported in a compact neighborhood
of $U_\infty$ and $m_\infty$ vanishes near $U_\infty$.
The currents $G_0$ and $G_\infty$ are the Poincar\'e
series associated with $m_0$ and $m_\infty$,
respectively.

According to this decomposition, we have
\[H = H_0 + H_\infty + H_\mathrm{diff}.\]

By the absolute and uniform convergence of the
spectral expansion of $G_{\mathrm{diff}}$, The distribution $H_\mathrm{diff}$ is coherent.  The distribution $H_\infty$ 
is also coherent by the long-distance behavior of $m_s$. The multiplicity function $m$ is then obtained by pairing
the appropriate component of $m_0$ with the volume forms
of the two subdomains. Note that the leading singularity of $m$ is independent
of the choices of $s_2$, $j$ and the cutoff function.

Thus, modulo coherent distributions, the geometric
expansion is determined by the contribution of the
Green current near the diagonal.

\subsection{The Gan-Gross-Prasad case}

As an illustration of Theorem \ref{thm-RTF-geo},
we consider the arithmetic Gan-Gross-Prasad
conjecture for unitary groups.

In the relative trace formula approach proposed by
W.~Zhang \cite{Zha12}, one of the problems at the
archimedean places is to compare the distribution
associated with archimedean local heights with the
derivative of a Jacquet--Rallis distribution.

In Section \ref{sec-semi-global}, we formulate a
semi-global comparison modulo coherent distributions
(Conjecture \ref{ggp-semi}).
Using the geometric expansion in
Theorem \ref{thm-RTF-geo}, we reduce this conjecture
to a local comparison of orbital integrals
(Conjecture \ref{ggp-local}).

More precisely, the local problem is to compare the
orbital integrals associated with the multiplicity
function with the derivatives of orbital integrals
associated with a Gaussian function, modulo orbital
integrals of Schwartz functions on the unitary side.

\s{\bf Acknowledgements.} This research is supported by the National Key Research and Development Program of China, Grant No. 2023YFA1009702. 

\s{\bf Use of artificial intelligence.}
The original manuscript was completed in 2025.
During the subsequent revision, ChatGPT was used
to assist with language editing and the verification
of mathematical arguments.

\section{Automorphic heat kernels and automorphic Green currents}
\label{sec-automorpic}

Let $G$ be a reductive Lie group. Following \cite[Chapter VII, Section 2]{KK96}, this definition
involves a 4-tuple $(G,K,\sigma,\kappa)$ where 
\begin{itemize}
\item $G$ is a Lie group and $K$ is a maximal compact subgroup of $G$, 
\item $\sigma$ is an involution on the Lie algebra $\fg$ of $G$ such that if we decompose
	\[\fg = \fk \oplus \fp\]
	where $\fk$ (resp. $\fp$) is the $+1$-eigenspace (resp. $-1$-eigenspace) of $\fg$
	under $\sigma$, then $\fk$ is the Lie algebra of $K$.
\item $\kappa$ is a nondegenerate $G$-invariant $\sigma$-invariant symmetric bilinear form on $\fg$ such that
	$\kappa|_\fk$ is negative definite, $\kappa|_\fp$ is positive definite and $\fk \perp \fp$.
\end{itemize}
For any $u \in \fp$, we shall write $||u|| = \kappa(u,u)^{1/2}$. In particular, $||\cdot||$ is a $K$-invariant
norm on $\fp$.

The space $\fp$ is identified with the tangent space of the $G$-homogeneous manifold $G/K$  at its origin. 

In the following, we assume that there is an element $J$ in the center of $K$ with $(\Ad(J)|_\fp)^2 = -1$. In particular, $\Ad(J)|_\fp$ yields a
$K$-invariant complex structure on $\fp$ and it induces a $G$-invariant complex structure on $G/K$. Let $n$ be the (complex) dimension of $G/K$.
Denote by $\fp_\BC$ the complexification of $\fp$. It decomposes to holomorphic and anti-holomorphic subspaces
\[\fp_\BC = \fp_+ \oplus \fp_-, \quad \fp_\pm = \left\{  X \in \fp_\BC \Big| \Ad(J)X = \pm \sqrt{-1}X \right\}.\] 

The nondegenerate $G$-invariant bilinear form $\kappa$ on $\fg$ induces a positive definite $K$-invariant bilinear pairing on
$\fp$, which induces a $G$-invariant \Kahler metric on $G/K$ with the associated $2$-form
\[\omega(X,Y) = \kappa(\Ad(J)X,Y), \quad X,Y \in \fp.\]

Denote by $\fp^*$  the dual space of $\fp$. We endow a Hermitian structure on the exterior algebra 
$\bigwedge \fp_\BC^*$. Denote by  $\kappa_{\fp^*}$ the bilinear pairing on $\fp^*$ dual to $\kappa|_{\fp}$.
The inner product $\kappa_{\fp^*}$ then induces a Hermitian pairing  
\[(\cdot|\cdot): \fp_\BC^* \times \fp_\BC^* \lra \BC.\] 
Moreover, the Hermitian pairing $(\cdot|\cdot)$ extends to the exterior algebra $\bigwedge \fp_\BC^*$ canonically so that 
we have the orthogonal decomposition
\[\bigwedge \fp_\BC^* = \bigoplus_{(p,q)} \bigwedge^{p,q} \fp_\BC^*, \quad 
\bigwedge^{p,q} \fp_\BC^* = \bigwedge^p \fp_+^* \otimes \bigwedge^q \fp_-^*.\]
Denote by
\[\Vol_G  = \frac{1}{n!} \omega^n \in \bigwedge^{n,n} \fp_\BC^*\]
the \Kahler volume form for $G/K$.

The Hodge star operator $*$ is the endomorphism on $\bigwedge \fp_\BC^*$, sending 
$\bigwedge^{p,q} \fp_\BC^*$ to $\bigwedge^{n-q,n-p} \fp_\BC^*$, characterized by
\[*\ov{\alpha} = \ov{*\alpha}, \quad (\alpha|\beta)\Vol_G = \alpha \wedge *\bar{\beta}.\]

The Lefschetz operator $L$ is the endomorphism on $\bigwedge \fp_\BC^*$, sending 
$\bigwedge^{p,q} \fp_\BC^*$ to $\bigwedge^{p+1,q+1} \fp_\BC^*$, given by
\[L: \bigwedge \fp_\BC^* \lra \bigwedge \fp_\BC^*, \quad \alpha \mapsto \alpha \wedge \omega.\]
The adjoint of $L$ with respect to the Hermitian pairing $(\cdot|\cdot)$ will be denoted by $\Lambda$.
The adjoint representation of $K$ on $\fp_\BC^*$ is extended to a unitary representation $\tau$ of $K$ on $\bigwedge \fp_\BC^*$. 
Denote by $\tau^{p,q}$ its subrepresentation on $\bigwedge^{p,q} \fp_\BC^*$. 

Denote by $C^\infty\left( G/K, \tau^{p,q} \right)$ the space of smooth functions $\varphi$ on $G$
valued in $\tau^{p,q}$ such that
\[\varphi(gk) = \tau^{p,q}(k)^{-1} \varphi(g), \quad g \in G^0, k \in K.\]
Then there is an isomorphism
\[A^{p,q}( G/K) \stackrel{\sim}{\lra} C^\infty\left( G/K,\tau^{p,q} \right), \quad \wt{\varphi}
\mapsto \varphi\]
given by
\[\langle \varphi(g), v \rangle = \left\langle \wt{\varphi}(gK), \left(\wedge^{p,q}T_e(L_g)\right)  (v) \right\rangle,
\quad g \in G, v \in \bigwedge^{p,q} \fp_\BC\]
where $T_e(L_g): \fp \ra T_{gK}(G/K)$ is the tangent map at $e$ of the left multiplication action
$L_g$ on $G/K$. In particular, the above operators $*,L,\Lambda$ also act on smooth forms on $G/K$.

The \Kahler manifold structure on $G/K$ gives that on $G^2/K^2$ naturally. We view $G/K$ as an analytic subset of $G^2/K^2$
by diagonal embedding. In particular, we view
\[\Vol_G \in \bigwedge^{n,n} (\fp_\BC^*)^2.\]
Note that 
\[\Delta G \bs G^2/K^2 \stackrel{\cong}{\lra} K \bs G/K, \quad (x,y) \mapsto x^{-1}y.\]
We identify
\[A^{p,q}(G^2/K^2)^{\Delta G} \stackrel{\sim}{\lra} C^\infty\left( K \bs G/K, \bigwedge^{p,q} (\fp_\BC^*)^2 \right)
\stackrel{\sim}{\lra} \bigoplus_{p_1+p_2 =p,  q_1+q_2 = q} C^\infty\left( K \bs G/K, \tau^{p_1,q_1} \boxtimes \tau^{p_2,q_2} \right).\]
Here, $C^\infty\left( K \bs G/K, \tau^{p_1,q_1} \boxtimes \tau^{p_2,q_2} \right)$ consists of functions
\[f(k_1gk_2) = \left(\tau^{p_1,q_1}\boxtimes \tau^{p_2,q_2}\right)(k_1, k_2^{-1}) f(g).\]
Moreover,
\[A^{p,q}( (G^2 - \Delta G \cdot K^2)/K^2)^{\Delta G} \stackrel{\sim}{\lra} C^\infty\left( K \bs (G-K)/K, \bigwedge^{p,q} (\fp_\BC^*)^2 \right).\]

Let $\fa$ be a maximal abelian subspace of $\fp$ which is unique up to the 
conjugation of $K$.
Denote by  $A = \exp(\fa)$ and $W = \RN_G(\fa)/Z_G(\fa)$ the Weyl group of $A$ which
acts on $\fa$ adjointly. Let $\fa_+$ be a fundamental domain of $\fa$ under this action. Then 
\[K \times \fa_+ \times K \lra G, \quad (k_1,u,k_2) \lra k_1 a_u k_2\]
is surjective. Moreover, the element $u\in\fa_+$ in
the decomposition $g=k_1a_uk_2$ is uniquely determined by $g$. Here, for each $u \in \fa_+$, denote by $a_u$ its image in $A$ under the exponential map.
Moreover, if we denote by
\[\fa_{++} = \left\{ t \in \fa_+ \Big|
\alpha(t) \not= 0 \text{ for any nonzero }
\alpha \in \fa^* \text{ with } \fg_\alpha \not= 0
\right\}.\]
then the restriction of the above morphism to $K \times \fa_{++} \times K$ is regular and it induces the following diffeomorphism
\[ \left(K \times \fa_{++} \times K\right)/Z_{K}(\fa) \stackrel{\sim}{\lra} G^0 \subset G.\]
Here,  any $c \in Z_{K}(\fa)$ acts on $K \times \fa_{++} \times K$ by $(k_1,t,k_2)\cdot c = \left( k_1c,t,c^{-1}k_2 \right)$.

Let $k_t$ be the differential form kernel of the heat
semigroup $e^{-t\Delta}$ on $G/K$. Thus
\[
k_t\in A^{n,n}(G^2/K^2)^{\Delta G},
\qquad t>0,
\]
and it satisfies the following conditions
\begin{itemize}
\item Evolution condition: for each $t>0$
\[ \left(\Delta_x + \frac{\partial}{\partial t}\right) k_t(x,y) = 0.\]
   Here, we normalize the Laplace operator $\Delta=dd^*+d^*d$ so that its eigenvalues are non-negative.
\item Initial condition: 
\[\lim_{t \ra 0} k_t(x,y) = \delta_x(y).\]
This means that for any $\varphi \in A^{p,q}_c(G/K)$, 
\[\lim_{t \ra 0} \pr_{1,*}\left( k_t^{(p,q)} \wedge \pr_2^* \varphi \right) = \varphi.\]
Here, $\pr_{i}$, $i=1,2$ denote the projections of $(G/K)^2$ to its two components and
$k_t^{(p,q)} \in A^{p,q}(G/K) \otimes A^{n-p,n-q}(G/K)$ denotes the $(p,q)$-component of $k_t$.
\end{itemize}

For a function $f$ on $\BR_{> 0}$, we consider its Laplace transform
\[L(f)(s) = \int_0^\infty f(t)e^{-st}dt.\]

In the following, we fix a nonzero real number $\rho_0$.

\begin{remark}
   For the rank one cases considered in \cite{OT03},  the number $\rho_0$ is normalized to be the half-sum of positive roots. See \cite[p. 457]{OT03}.
\end{remark}

\begin{thm}[Local theory] \label{thm-main-local} 

	For any $s \in \BC$, consider
	\[m_s(x,y) = L(\Lambda k_t(x,y))(s^2-\rho_0^2)\] 
	where $\Lambda: A^{n,n}(G^2/K^2) \ra A^{n-1,n-1}(G^2/K^2)$ is the adjoint of the Lefschetz operator. 
	Then for any $s$ with $\Re(s^2 - \rho_0^2) > 0$ and $x \not= y$, the above Laplace transform is absolutely convergent. Moreover,  
 $\{m_s\}_s$ is the unique family of forms in $A^{n-1,n-1}( (G^2-\Delta G \cdot K^2)/K^2)^{\Delta G}$ which is holomorphic
    in $s$ and satisfies the following properties
	\begin{itemize}
		\item it is Laplacian eigen: $\Delta_x m_s = -(s^2 - \rho_0^2)m_s$.
	\item it has the ``short-distance behavior'': Denote $\Psi\in \bigwedge^{n,n}(\fp^*_\BC\oplus\fp^*_\BC)$ given by
\[\Psi=b^*\Vol_G\] 
 where $b\colon \fp\oplus\fp\to \fp,(u,v)\mapsto u-v$ the subtraction and $b^*\colon\fp_\BC^*\to \fp_\BC^*\oplus\fp_\BC^*$. Then we have:
  
  Case $n=1$.
  \[\lim_{u\to 0}\left(m_s(a_u)+\frac{\log\|u\|}{2\pi}\Lambda\Psi\right),\]
  exists and is finite.

  Case $n=2$. When $u\to 0$,
  \[
    m_s(a_u)
    =\frac{1}{4\pi^2}\|u\|^{-2}\Lambda\Psi
      +O\left(1+\bigl|\log\|u\|\bigr|\right).
\]

  Case $n\geqslant 3$. When $u\to 0$,
  \[m_s(a_u)-\frac{\Gamma(n-1)}{4\pi^n}\|u\|^{-2n+2}\Lambda\Psi=O(\|u\|^{-2n+4}).\]
   \item it has the ``long-distance behavior'': for every $\varepsilon>0$ and $0<B<1$, there exists
    $C_{\varepsilon,B}>0$ such that, whenever
    $\sigma=\Re(s^2-\rho_0^2)>0$ and $u\in\fa_+$ with
    $\norm{u}\geqslant\varepsilon$, we have
    \[
        \norm{m_s(a_u)}
        \leqslant \frac{C_{\varepsilon,B}}{\sigma}
        \exp\bigl(-B\sqrt{\sigma}\,\norm{u}\bigr).
    \]
    \end{itemize}
\end{thm}

We fix a $\BQ$-structure on $G$. Let $\Gamma$ be an arithmetic subgroup in $G$. Suppose $\Gamma$ is neat 
so that the \Kahler manifold structure on $X = \Gamma \bs G / K$ are pushed down from those on its universal covering $G/K$. 

\begin{thm}[Global theory] \label{thm-main-global} 
	Assume the Shimura variety $X = \Gamma \bs G /K$ is compact.  Consider the Poincare series
	\[G_s(x,y) = \sum_{\gamma \in  \Gamma} m_s( x^{-1} \gamma y).\]
	We have the following.
    \begin{itemize}
        \item It is absolutely convergent for $\Re(s^2 - \rho_0^2) \gg 0$ off the diagonal and gives a current $G_s \in D^{n-1,n-1}(X^2)$. 
    For any smooth form $\varphi$ on $X$,  
    \[ \int_X G_s(x,\cdot) \wedge (\rho_0^2 - s^2 - \Delta) \varphi   = 
    -2\Lambda \varphi(x).\]
\item It admits a meromorphic continuation to the whole $s$-plane as following:  for any $s_1,s_2 \in \BC$ with their real parts larger than $\rho_0$, any integer $j\geqslant n$, and any $(p,q)$
	\begin{equation}\label{equ-intro-spec}
	\left(G_{s_1}^{(p-1,q-1)}-\delta_{s_1,j}G_{s_2}^{(p-1,q-1)}\right)(x,y) 
	=2(-1)^{j+p+q}(s_1^2-s_2^2)^j
	\sum_{\varphi} \frac{1}{(s_1^2 - \rho_0^2 + \lambda(\varphi))(s_2^2 - \rho_0^2 + \lambda(\varphi))^j}   
	(\Lambda\varphi)(x)(*\overline\varphi)(y).
	\end{equation}
	Here, the differential operator
	\[\delta_{s_1,j} = \sum_{k=1}^j \frac{(s_1^2-s^2)^{k-1}}{(k-1)!}\left( \frac{1}{2s} \frac{d}{ds} \right)^{k-1}\]
	and $\varphi$ runs over an orthonormal basis of the Hilbert space consisting of $\tau^{p,q}$-valued forms on $X$ with Laplacian eigenvalue $\lambda(\varphi)$. The summation over $\varphi$ converges absolutely and locally uniformly for all $x,y \in X$.
   \item At $s=\rho_0$, $G_s$ has a simple pole. Consider
    \[G(x,y)=-i\lim_{s\to\rho_0}\Big(G_s(x,y)-\frac{2\rho_0\Res_{s=\rho_0}G_s(x,y)}{s^2-\rho_0^2}\Big).\]
    Then $G$ is a harmonic Green current on $X^2$ for $\Delta X$.
    \end{itemize}
\end{thm}

\s{\bf Example.} Consider the Shimura curve case $G = \SL_2(\BR)$ and $K = \SO_2(\BR)$. We have the polar decomposition
$G = K \exp(\fa_+) K$ with the positive Weyl chamber $\fa_+ = \BR_{\geq 0}$ and
\[\exp: \fa_+ \lra G, \quad u \mapsto a_u = \matrixx{e^{u}}{0}{0}{e^{-u}}.\]
For distinct $x,y \in G/K$, write
\[\rho(x,y) = \cosh^{-1}\left( \frac{|z-w|^2}{2\Im z \Im w} + 1 \right), \quad z = x \cdot i, \quad w = y \cdot i.\]
which is induced by standard hyperbolic metric
\[\frac{dx^2+dy^2}{y^2}\]
One verifies this metric coincides with $2^{-1}\kappa$ on $\fp$, $\kappa$ the killing form.
Note that $\rho(gx,gy) = \rho(x,y)$ for any $g \in G$ so that $\rho$ is determined by $\rho(y) = \rho(1,y)$. Moreover,
$\rho(k_1 y k_2) = \rho(y)$ for any $k_1,k_2 \in K$ so that we only need to consider $y = a_u$. In fact, $\rho(a_u) = 2u=\pair{u,u}_\fp^{1/2}$.

Denote by
\[p_2(x,y,t) = \frac{1}{2}\Lambda k_t (x,y), \quad \rho >0.\]
Then $p_2(x,y,t)$ satisfies
\begin{itemize}
	\item $(\Delta + \frac{\partial}{\partial t}) p_2 = 0$;
	\item $\lim_{t \ra 0} \int_{G/K} p_2(x,y,t) \phi(y)dy = \phi(x), \quad \phi \in C_c^\infty(G/K)$.
\end{itemize}
By \cite[Theorem 1.1]{nog}, $p_2(x,y,t) = p_2(\rho(x,y),t)$ with 
\[p_2(\rho,t) = \frac{1}{4\pi^{3/2}} t^{-3/2} e^{-t/4} \int_\rho^\infty \frac{ae^{-a^2/4t}}{(2\cosh(a) - 2\cosh(\rho))^{1/2}} da.\]

For any $A,B > 0$, we have
\[\int_0^\infty t^{-3/2} e^{-B^2/t - A^2 t} dt = \frac{\sqrt{\pi}}{B} e^{-2AB}.\]
Then for $s > 1$, 
\[L(p_2(\rho,\cdot))(s(s-1)) = \frac{1}{2\pi} \int_\rho ^\infty \frac{e^{-(s-1/2)a}}{\sqrt{2\cosh a - 2\cosh \rho}} da.\]
By \cite[(7.4.9) p.174]{Leb63}, we have
\[\int_\rho^\infty \frac{e^{-(s-1/2)a}}{\sqrt{2\cosh a -2\cosh \rho}} da = Q_{s-1}(\cosh \rho)\]
where
\[Q_s(b) = \int_0^\infty (b + \sqrt{b^2-1} \cosh x)^{-s-1} dx, \quad b > 1\]
is the Legendre function of the second type. Thus 
\[L(p_2(\rho,\cdot))(s(s-1)) = \frac{1}{2\pi} Q_{s-1}(\cosh \rho).\]

Taking $\rho_0=1/2$, we obtain
\[
m_{s-1/2}(x,y)
=\frac{1}{\pi}Q_{s-1}(\cosh\rho(x,y)).
\]
In particular, the automorphic Green function considered by
Hejhal \cite{Hej83} is related to our Poincar\'e series by
\[
G_s^{\mathrm{Hej}}(x,y)
=-2\sum_{\gamma\in\Gamma}
Q_{s-1}(\cosh\rho(\gamma x,y))
=-2\pi G_{s-1/2}(x,y).
\]
Thus, with our normalization, the harmonic Green current
in Theorem~\ref{thm-main-global} is given by
\[
G(x,y)=\frac{i}{2\pi}\lim_{s\to1}
\left(
G_s^{\mathrm{Hej}}(x,y)
-\frac{\Res_{s=1}G_s^{\mathrm{Hej}}(x,y)}{s(s-1)}
\right).
\]

\section{The heat kernel}

\subsection{Heat kernels on homogeneous spaces}\label{sec-heat-homo}

In this subsection, we remind ourselves of results on the existence and estimates of heat kernels on homogeneous spaces.

Let $G$ be a connected real Lie group acting transitively and effectively on a manifold $M$ of dimension $n$ with compact stabilizer. Consider the following objects \label{data*}:
\begin{enumerate}
\item an invariant metric $g$ on $M$,
\item an equivariant vector bundle $E$ on $M$, i.e. for each $h\in G$, there exists a linear map $E_x\to E_{h(x)}$ that satisfies usual associative conditions.
\item a generalized Laplacian $H$ on $E$ invariant by $G$.
\end{enumerate}  
Let us explain more on definition and properties of generalized Laplacian $H$. Firstly, $H:\Gamma(M,E)\to\Gamma(M,E)$ is a second order differential operator. In local charts $U\subseteq M$ with open embedding $U\incl\BR^n$, and $E$ is trivialized to be $\BR^m$, we can write 
\[H(x)=-\sum_{i,j=1}^n g^{ij}(x)\partial_i\partial_j+\sum_{i=1}^nA_i(x)\partial_i+B(x).\]
Here $x\in U\incl\BR^n$, $(g^{ij})$ is the inverse of the matrix
$(g_{ij})=(g(\partial_i,\partial_j))$, $A_i(x),B(x):\BR^m\to\BR^m$ are linear maps. The generalized Laplacian condition is reflected on the coefficients of operators $\partial_i\partial_j$.

For each smooth map $f:M\to M$ with an isomorphism of vector bundles $E\cong f^*E$, there is an induced map $f^*:\Gamma(M,E)\to\Gamma(M,E)$, hence a pushforward of $H$ defined by $f_*H(s)=H(f^*s)$, $s\in\Gamma(M,E)$. The condition that $H$ is $G$-invariant means for each $h\in G$, $h_*H=H$.

There is a natural way to construct generalized Laplacians using connections. A connection $\nabla$ on a vector bundle $E$ is a map $\nabla:\Gamma(M,E)\to\Gamma(M,T^*M\otimes E)$ satisfying Leibniz rule:
\[\nabla(fs)=df\otimes s+f\nabla(s),\quad f\in C^\infty(M),s\in\Gamma(M,E).\]
If $\nabla^E$ and $\nabla^F$ are connections on $E$ and $F$ respectively, we can define tensor product connection
\[\nabla^E\otimes\nabla^F(s\otimes t)=\nabla^E(s)\otimes t+s\otimes\nabla^F(t),\quad s\in\Gamma(M,E),t\in\Gamma(M,F).\]
The dual connection on $E^*$ is defined to satisfy
\[d(\varphi(s))=\nabla^*(\varphi)(s)+\varphi(\nabla(s)),\quad\varphi\in\Gamma(M,E^*),s\in\Gamma(M,E).\]
If $(M,g)$ is a Riemannian manifold, the Levi-Civita  connection on $TM$ is the unique connection satisfying the following connections.
\begin{itemize}
    \item For $X,Y\in\Gamma(M,TM)$, we have $\nabla_XY-\nabla_YX=[X,Y]$, where $[X,Y]$ is Lie bracket.
    \item For $X,Y,Z\in\Gamma(M,TM)$, we have $Z(g(X,Y))=g(\nabla_Z X,Y)+g(X,\nabla_Z Y)$.
\end{itemize}

For each connection $\nabla^E$ on $E$, we can define a generalized Laplacian
\[\Delta^E:\Gamma(M,E)\xrightarrow{\nabla^E}\Gamma(M,T^*M\otimes E)\xrightarrow{\nabla^{T^*M}\otimes\nabla^E}\Gamma(M,T^*M\otimes T^*M\otimes E)\xrightarrow{-\tr}\Gamma(M,E).\]
We think of $\nabla^E$ as a first order differential operator with extra coefficients in $T^*M$. Then the composition of two connections becomes a second order differential operator with extra coefficients in $T^*M\otimes T^*M$, while the last step contracts the extra coefficients.

It is known that for any generalized Laplacian $H$ on $E$, there is a unique connection $\nabla^E$ and $F\in\Gamma(M,\End(E))$ such that
\[H=\Delta^E+F.\]
If $H$ is $G$-invariant, then $\nabla^E$ and $F$ are both $G$-invariant by the uniqueness. For more details on generalized Laplacians, see \cite[Chapter 2, Section 2.1]{BGV92}.

We need to define a $C^l$ norm on $\Gamma(M,E)$ or related function spaces.
\begin{itemize}
	\item Choose a $G$-invariant Hermitian metric on $E$.
\end{itemize} 
There is a natural way to extend the Hermitian metric on $E$ and $TM$ to tensor products of $TM$, $T^*M$, $E$ and $E^*$. The resulting metric is still $G$-invariant.

For each $l\geqslant 0$, define
\[\|s(x)\|_l=\sup_{0\leqslant r\leqslant l}\{|(\nabla^E)^rs(x)|\},\quad x\in M,s\in\Gamma(M,E).\]

We know $M$ is a complete Riemannian manifold, hence the distance function $d(x,y)$ makes sense. Denote the open ball by $B(x,r)=\{y\in M\mid d(x,y)<r\}$.

The heat kernel associated to $H$ is $k_t(x,y)\in\Gamma(\BR_{>0}\times M\times M,p_2^*E\otimes p_3^* E^*)$ satisfying for each $s\in\Gamma(M,E)$,
\[(e^{-tH}s)(x)=\int_M k_t(x,y)s(y)dy.\]
Here $dy$ is volume form on $M$ induced by the metric, $p_2,p_3$ are projections of $\BR_{>0}\times M\times M$ to second and third component.

Equivalently, $k_t(x,y)$ is the unique solution that is $C^1$ in $t$ and $C^2$ in $(x,y)$ such that
\begin{align*}
    (\partial_t+H_x)k_t(x,y)&=0\\
    \lim_{t\to 0}k_t(x,y)&=\delta_x(y).
\end{align*}
Here $H_x$ means differentiate in $x$-variable, $\delta_x(y)$ is the Dirac operator.

The heat kernel $k_t(x,y)$ satisfies the semi-group property
\[k_{t+s}(x,y)=\int_Mk_t(x,z)k_s(z,y)dz.\]

\begin{remark}
	Since $H$ is invariant, $k_t(x,y)$ is invariant as well, i.e. $k_t(x,y)=k_t(gx,gy)$ for any $g\in G$.
\end{remark}

\begin{remark}\label{two way}
The formulation here is different from introduction. We shall explain here. 
Let $M$ be a complex K\"{a}hler manifold of complex dimension $m$, $E=\Lambda^{p,q}M$, $k_t(x,y)$ the heat kernel in above sense. The metric on $E$ gives an identification 
\[\vee\colon E\cong E^*,\quad \alpha\mapsto \big(\beta\mapsto \pair{\beta,\alpha}\big).\]
This is anti $\BC$-linear. Define
\[p_t(x,y)=(-1)^{p+q}\ol*_y\vee_y^{-1} k_t(x,y)\in\Gamma(M\times M,p_1^*\Lambda^{p,q}M\otimes p_2^*\Lambda^{m-p,m-q}M).\]
where $\ol *$ means $*$ followed by complex conjugation (or the reverse order, since they commute). It is clear from the identity
\[\pair{\alpha,\beta}\vol=\alpha\wedge*\ol\beta=(-1)^{p+q}(*\ol\beta)\wedge\alpha,\quad \alpha,\beta\in\Lambda^{p,q}M,\]
that
\[e^{-t\Delta}\eta(x)=\int_Mp_t(x,y)\wedge\eta(y),\quad \eta\in\Gamma(M,\Lambda^{p,q}M).\]
\end{remark}

Our first task is the existence and uniqueness of heat kernel on $M$.

Denote
\[q_t(x,y)=(4\pi t)^{-n/2}\exp\big(-d(x,y)^2/4t\big).\]
Fix a point $y$. For any formal power series $s_t\in\Gamma(M,E)[[t]]$, we have
\[(\partial_t+H_x)(q_ts_t)=q_ts'_t\]
for a formal Laurant series $s'_t$. By \cite[Chapter 2, Section 2.5]{BGV92}, there exists a unique formal power series 
\[\Phi(x,y)=\sum_{i=0}^\infty t^i\Phi_i(x,y)\in\Hom(E_y,E_x)[[t]],\]
for all fixed $y$ and $x$ near $y$, such that
\[(\partial_t+H_x)(q_t\Phi)=0\]
Moreover, $\Phi_i(x,y)$ is smooth in both $x$ and $y$ when restricted to $x$ near $y$. We also have $\Phi_0(x,x)=I$, the identity map. Since all objects are $G$-invariant, we have $\Phi(x,y)=\Phi(gx,gy)$ for any $g\in G$. This implies that $\exists\varepsilon>0$ such that $\Phi(x,y)$ is defined for all $d(x,y)<\varepsilon$.

With this $\varepsilon$ in hand, consider
\[k_t^N(x,y)=\psi(d(x,y)^2)q_t(x,y)\sum_{i=0}^N t^i\Phi_i(x,y),\]
where $\psi\colon \BR\to [0,\infty)$ is a cut-off function, i.e.
\begin{itemize}
	\item $\psi(x)=1$ for $|x|<\frac{1}{4}\varepsilon^2$ and $\psi(x)=0$ for $|x|>\frac{1}{2}\varepsilon^2$.
	\item $\psi$ is smooth.
\end{itemize}
Then $k^N_t(x,y)$ is smooth when $t>0$ for all $x,y\in M$ and is supported in $d(x,y)<\varepsilon$.

Following the iteration process in \cite[Section 2.4]{BGV92} and \cite[Lemma 2.3]{Don79}, we can state results on short time pointwise estimate of heat kernels.

\begin{thm}\label{estimate}
    Let $M$, $E$ be as in above.
	\begin{enumerate}
		\item The heat kernel $k_t(x,y)$ exists and is unique.
		\item Fix $T>0$. For any $k,l\geqslant 0$ integers, there exists $A>0$ such that for all $0 < t \leq T$ and for all $x,y\in M$,
		\[\|\partial_t^k(k_t-k_t^N)(x,y)\|_l\leqslant At^{N-n/2-l/2-k+1}\]
		Moreover, there exists $\varepsilon>0$ such that for all $C>4$, $k,l\geqslant 0$ integers, there exists $A'>0$ such that for all $d(x,y)\geqslant \varepsilon$, we have
		\[\|\partial_t^k(k_t-k_t^N)(x,y)\|_l\leqslant A't^{N-n/2-l/2-k+1}\exp\Big(-\frac{d(x,y)^2}{Ct}\Big).\]
		\item Fix $T>0$. For any $k,l\geqslant 0$ integers, there exists $A>0$ such that for all $0 < t \leq T$ and for all $x,y\in M$,
		\[\|\partial^k_tk_t(x,y)\|_l\leqslant At^{-n/2-l/2-k}.\]
		Moreover, there exists $\varepsilon>0$ such that for all $C>4$, $k,l\geqslant 0$ integers, there exists $A'>0$ such that for all $d(x,y)\geqslant \varepsilon$, we have
		\[\|\partial^k_tk_t(x,y)\|_l\leqslant A't^{-n/2-l/2-k}\exp\Big(-\frac{d(x,y)^2}{Ct}\Big).\]
	\end{enumerate}
\end{thm}

Using the estimate in above Theorem, we deduce:

\begin{cor}\label{asy-rmk}
    The asymptotic expansion of $k_t(x,x)$ as $t\to 0$ is
\[(4\pi t)^{-n/2}\sum_{i=0}^\infty t^i\Phi_i(x,x).\]
\end{cor}

\begin{remark}
    In \cite{Don79}, the author does not assume $G$-action, only $\Gamma$ acts on $M$ with compact quotient $X$. The estimate Theorem \ref{estimate} comes from compactness of $X$.
\end{remark}

\subsection{Heat kernels on quotients of homogeneous spaces}\label{heat-ker-quo}

Let $\Gamma$ be a discrete subgroup of $G$ acting freely on $M$. Consider $X=\Gamma\bs M$. Objects like $E$ and $H$ naturally descend to $X$.

The paper \cite[Theorem 4.3]{Don79} deals with scalar Laplacian on $X$. Its proof generalizes straightforward to generalized Laplacian case. Indeed, its proof relies on two ingredients. One is the following property of heat kernel, marked P4 in \cite[\S3, p.488]{Don79}:

\begin{itemize}
    \item For $T>0$ arbitrary and $0<t\leqslant T$ one has, when $M$ is of dimension $n$,
    \[\|d^i_td^j_xd^k_y E(t,x,y)\|\leqslant C_1 t^{-n/2-i-j-k}\exp\Big(\frac{-d^2(x,y)}{4t}\Big)\]
    for $0\leqslant i,j,k\leqslant 1$ and $d$ denoting the exterior derivative. Here $C_1$ depends only on $T$.
\end{itemize}

Here in the notation of \cite{Don79}, $E(t,x,y)$ is scalar heat kernel. Theorem \ref{estimate} (3) proves this property with slightly different constant but essentially the same Gaussian type bound.

Another ingredient is the following:

\begin{lem}[{\cite[Lemma 4.1]{Don79}}]\label{ball-estimate}
    Let $M$ be a manifold whose sectional curvatures are bounded from below by $D_1$. Then if $B(x,r)$ is any ball of radius $r$ in $M$, i.e. $B(x,r)=\{y\in M\mid d(x,y)<r\}$, for some $x\in M$, one has $\vol(B(x,r))\leqslant D_2e^{D_3r}$ for constants $D_2$, $D_3$ depending only on $D_1$ and the dimension of $M$.
\end{lem}
The assumption of this lemma is satisfied in our case.
Indeed, by homogeneity, the sectional curvature is
bounded below by its minimum over the two-dimensional
subspaces of the tangent space at a fixed point.

We summarize results we need.

\begin{thm}\label{thm-heat-global}
	Fix $T_2>T_1>0$. For $T_1\leqslant t\leqslant T_2$, the series
	\[k^\Gamma_t(x,y)=\sum_{\gamma\in\Gamma}k_t(\gamma x,y)\]
	converges absolutely in the local $C^l$ topology.
	\begin{enumerate}
		\item $k^\Gamma_t(x,y)$ is $\Gamma$-invariant in the sense that
		\[k^\Gamma_t(\gamma_1x,\gamma_2y)=k^\Gamma_t(x,y).\]
		\item $k^\Gamma_t(x,y)$ is the heat kernel on $X$.
		\item For $x,y$ in a compact set, there is constant $C'$ depending on $k,l$ such that for all $0<t\leqslant T_2$,
		\[\|\partial^k_tk^\Gamma_t(x,y)\|_l\leqslant Ct^{-n/2-l/2-k}\]
	\end{enumerate}
\end{thm}

\section{The Laplace transform of the heat kernel}

\subsection{Gaussian bounds on heat kernels}

In this section, we develop results based on \cite{Gri97} and \cite{Gri99} to bound Laplace transform of heat kernel.

Let $G,M,E,H$ be in Section \ref{sec-heat-homo}. Endow $E$ with a $G$-invariant Hermitian metric. Assume $H$ is self-adjoint and non-negative with respect to the metric. Denote $k_t(x,y)$ the heat kernel. Since $H$ is assume to be self-adjoint and non-negative, so is $k_t(x,x)$.

Write $H=\Delta^E+F$ with $\Delta^E$ associated to the connection $\nabla^E$ and $F\in\Gamma(M,\End(E))$. As usual, the metric on $E$ induces Hermitian metrics on various bundles constructed from $E$, say $\Lambda^pE\otimes\Lambda^qE^*$. If $e_1,\ldots,e_m$ is an orthogonal basis of $E_x$, $e_1^*,\ldots,e_m^*$ the dual basis, then $e_I\wedge e_J^*$ form an orthogonal basis of $\Lambda^pE_x\otimes\Lambda^qE_y^*$, where $I,J\subseteq\{1,\ldots,m\}$ with $\#I=p$, $\#J=q$, and $e_I=e_{i_1}\wedge\cdots\wedge e_{i_p}$, $i_1<\cdots<i_p$ $i_j\in I$. Similarly for $e^*_J$. Denote by $\pair{\cdot,\cdot}$ the metric and $|\cdot|$ the norm on $E$ and the induced metric on $\Lambda^pE\otimes\Lambda^qE^*$. In particular, for $k_t(x,y)\in \Hom(E_y,E_x)$, its norm is well-defined. Usually we do not use operator norm, unless specially mentioned. This does not matter because Hermitian norm and operator norm are mutually bounded, depending only on $\rank\; E$.

We shall need the following Theorem based on \cite[Theorem 3.1]{Gri97}. Note that \cite{Gri97}  only deals with scalar Laplacian but considers arbitrary Riemannian manifolds. Classical Laplacians on forms have been considered, see for example \cite{CZ07} and \cite{Dev14}.

We first recall the definition of regular functions in \cite{Gri97}.

\begin{defn}
	A real valued function $f(t)$ on $t\in(0,\infty)$ is called regular if
	\begin{itemize}
		\item $f>0$ and non-decreasing.
		\item There exists $A\geqslant 1$ and $\gamma >1$ such that for all $t_1<t_2$, we have
		\[\frac{f(\gamma t_1)}{f(t_1)}\leqslant A \frac{f(\gamma t_2)}{f(t_2)}.\]
	\end{itemize}
\end{defn}

\begin{thm}[Analogue of {\cite[Theorem 3.1]{Gri97}}]\label{Gauss-bound}
	Let $(M,E)$ be as above. Let $x,y\in M$. Suppose there are regular functions $f(t)$, $g(t)$ such that for all $t>0$, we have
	\[|k_t(x,x)|\leqslant f(t)^{-1},\quad |k_t(y,y)|\leqslant g(t)^{-1}.\]
	Then for all $C>4$, there exists $0<\delta<1$ depending only on $(C,f,g)$, and constant $C'>0$ depending on $(C,f,g,\rank\; E)$, such that for all $t>0$, we have
	\[|k_t(x,y)|\leqslant \frac{C'}{\sqrt{f(\delta t)g(\delta t)}}\exp\Big(-\frac{d(x,y)^2}{Ct}\Big).\]
\end{thm}
\begin{proof}
We follow the proof of \cite[Theorem 3.1]{Gri97}, working directly
on $M$. For $u(t)=k_t(\cdot,x_0)v$, $v\in E_{x_0}$, and a bounded
real Lipschitz weight $\xi$ with bounded derivatives, integration
by parts gives, with $w=e^{\xi/2}u$,
\[
  \frac{d}{dt}\int_M e^\xi |u|^2
  =-2\|H^{1/2}w\|_2^2
   +\int_M \left(\partial_t\xi+\tfrac12|d\xi|^2\right)|w|^2.
\]
This gives the integral maximum principle of
\cite[Proposition 2.3]{Gri97}. The distance weights used there
are obtained by truncating the distance and passing to the limit.
For every $R>0$, Theorem~\ref{estimate} and
Lemma~\ref{ball-estimate} give
$\int_{M\setminus B(x_0,R)}|u(t)|^2\to0$ as $t\ra 0$.
Thus the iteration in \cite[Theorem 2.1]{Gri97} applies on $M$.
Summing over an orthonormal basis of $E_{x_0}$ and using the
semigroup identity in Lemma~\ref{integral-calculation}, we obtain
the stated bound by the same Cauchy--Schwarz argument as in
\cite[Theorem 3.1]{Gri97}.
\end{proof}

We shall also use the following.

\begin{lem}[Integral maximum principle, {\cite[Proposition 2.3]{Gri97}}]\label{max principle}
    Fix $x_0\in M$. Then the integral $\int_M |k_t(x,x_0)|^2dx$ is non-increasing in $t$.
\end{lem}

We prove a Cauchy type inequality.

\begin{lem}\label{integral-calculation}
    Denote by $\rank\;E=m$.
    \begin{enumerate}
        \item We have
        \[\int_M |k_t(x,y)|^2dy=\tr(k_{2t}(x,x)).\]
        \item We have
        \[|k_{2t}(x,y)|^2\leqslant m\int_M |k_t(x,z)|^2dz\int_M |k_t(z,y)|^2dz.\]
    \end{enumerate}
\end{lem}
\begin{proof}
    (1): Let $e_1,\ldots,e_m$ be an orthonormal basis of $E_x$. Then $k_t(x,y)=\sum_i e_i\otimes a_i(y)\in E_x\otimes E_y$, where $a_i(y)\in E_y$. The semi-group property implies
    \[k_{2t}(x,x)=\int_M k_t(x,y)k_t(y,x)dy=\sum_{i,j} e_i\otimes e_j\int_M\pair{a_i(y),a_j(y)}dy.\]
    Taking trace, we see
    \[\int_M|k_t(x,y)|^2dy=\sum_i\int_M\pair{a_i(y),a_i(y)}dy=\tr(k_{2t}(x,x)).\]

    (2): Fix $x,y\in M$. We show if $p(z)\in E_x\otimes E_z$ and $q(z)\in E_z\otimes E_y$ are smooth sections, then
    \[\Big|\int_M \pair{p(z),q(z)}_zdz\Big|^2\leqslant m\int_M |p(z)|^2dz\int_M |q(z)|^2dz.\]
    Here $\pair{-,-}_z$ means pairing in $z$ variable.
    
    This is a local question, hence we may find $e_i$ to be a local orthonormal basis of $E$. Let $a_i\in E_x$, $b_j\in E_y$ be orthonormal basis. Then we can write $p(z)=\sum a_i\otimes e_j(z)p_{ij}(z)$, $q(z)=\sum e_i(z)\otimes b_j q_{ij}(z)$. Then
    \begin{align*}
        &\Big|\int_M \pair{p(z),q(z)}_zdz\Big|^2=\Big|\sum_{i,k}a_i\otimes b_k\int_M\sum_j p_{ij}(z)\overline q_{ik}(z)dz\Big|^2=\sum_{i,k}\Big|\sum_j\int_Mp_{ij}(z)\overline q_{ik}(z)dz\Big|^2\\
        \leqslant &m\sum_{i,j,k}\Big|\int_M p_{ij}(z)\overline q_{ik}(z)dz\Big|^2\leqslant m\sum_{i,j,k}\int_M |p_{ij}(z)|^2dz\int_M|q_{jk}(z)|^2dz\\
        \leqslant &m\sum_{i,j,k,l}\int_M |p_{ij}(z)|^2dz\int_M|q_{kl}(z)|^2dz=m\int_M |p(z)|^2dz\int_M |q(z)|^2dz.
    \end{align*}
    Now $k_{2t}(x,y)=\int_M \pair{k_t(x,z),k_t(z,y)}_zdz$, hence the claim.
\end{proof}

We derive a Theorem that we shall apply later.

\begin{thm}\label{Gauss-bound3}
    Consider the function
	\[f(t)=\begin{cases}
		t^{n/2} & 0< t\leqslant 1\\
		1& t\geqslant 1
	\end{cases}\]
    For any $C>4$, there is $A>0$ such that for all $x,y\in M$,
    \[|k_t(x,y)|\leqslant \frac{A}{f(t)}\exp\Big(-\frac{d(x,y)^2}{Ct}\Big).\]
\end{thm}
\begin{proof}
    Since for any $\gamma>1$, we have $f(\gamma t)\leqslant \gamma^{n/2}f(t)$, hence $f(t)$ is regular.
    
    Since $k_t(x,x)$ is $G$-invariant, we only need to prove that for any $x \in M$,
    there exists $A>0$ such that
    \[|k_t(x,x)|\leqslant Af(t)^{-1}\]
    and then apply Theorem \ref{Gauss-bound}. By Corollary \ref{asy-rmk}, $t^{n/2}k_t(x,x)$ is continuous at $t=0$, hence there is a constant $A$ such that the above inequality holds for $t\leqslant 1$. Moreover, by Lemma \ref{integral-calculation}
    \[\int_M|k_t(x,y)|^2dy=\tr(k_{2t}(x,x)),\]
    which is non-increasing in $t$ by Lemma \ref{max principle}. Since $k_t(x,x)$ can be viewed as semi-positive definite symmetric transformation, we see $\tr(k_t(x,x))$ and $|k_t(x,x)|$ are mutually bounded depending only on $\rank\;E$. Thus the inequality holds for all $t>0$.
\end{proof}

\subsection{The Laplace transform on homogeneous spaces}

Let $G,M,E,H$ be as in Section \ref{sec-heat-homo}.  Assume the $G$-vector bundle $E$ is equipped with a $G$-invariant Hermitian metric with respect to which the generalized Laplacian $H$ is self-adjoint and non-negative.

Identify $E^*$ with $E$, we may view $k_t(x,y)\in\Gamma(M\times M,p_1^*E\otimes p_2^*E)$. That $H$ is self-adjoint implies $k_t(x,y)=k_t(y,x)^*$.

\begin{defn}
	The Laplace transform of $k_t(x,y)$ is defined by
	\[Q_s(x,y)=\int_0^\infty e^{-st}k_t(x,y)dt.\]
\end{defn}

We first prove convergence of Laplace transform.

\begin{prop}\label{Laplace main1}
	For any $\varepsilon>0$ and $0<B<1$, there exists constant $A>0$ such that for any $s>0$, $d(x,y)\geqslant\varepsilon$, we have
		\[\int_0^\infty e^{-s^2t}|k_t(x,y)|dt\leqslant\frac{A}{s^2}\exp(-Bsd(x,y)).\]
\end{prop}
\begin{proof}
By Theorem \ref{Gauss-bound3}, for any $C>4$, there exists $A>0$ such that for all $s>0$, $\varepsilon>0$ all $d(x,y)\geqslant\varepsilon$, 
\[\int_0^\infty e^{-s^2t}|k_t(x,y)|dt\leqslant A\int_0^1 t^{-n/2}e^{-s^2t}\exp\Big(-\frac{d(x,y)^2}{Ct}\Big)dt+A\int_1^\infty e^{-s^2t}\exp\Big(-\frac{d(x,y)^2}{Ct}\Big)dt.\]

Choose $C'>C$. Then
\begin{align*}
	&\int_0^1 t^{-n/2}e^{-s^2t}\exp\Big(-\frac{d(x,y)^2}{Ct}\Big)dt\\
    =&\int_0^1 t^{-n/2}e^{-s^2t}\exp\Big(-\frac{d(x,y)^2}{C't}-\frac{d(x,y)^2}{t}\big(\frac{1}{C}-\frac{1}{C'}\big)\Big)dt\\
    \leqslant &\int_0^1 t^{-n/2}e^{-s^2t}\exp\Big(-\frac{d(x,y)^2}{C't}-\frac{\varepsilon^2}{t}\big(\frac{1}{C}-\frac{1}{C'}\big)\Big)dt
\end{align*}
Now
\[t^{-n/2}\exp\Big(-\frac{\varepsilon^2}{t}\big(\frac{1}{C}-\frac{1}{C'}\big)\Big)\]
is bounded in $t\leqslant 1$, hence there exists $A'>0$ such that
\[\int_0^\infty e^{-s^2t}|k_t(x,y)|dt\leqslant A'\int_0^\infty e^{-s^2t}\exp\Big(-\frac{d(x,y)^2}{C't}\Big)dt\]
By the following Lemma \ref{computation2}, for any $0<\delta<4$ we see
	\[\int_0^\infty e^{-s^2t}|k_t(x,y)|dt\leqslant A'\int_0^\infty e^{-s^2t}\exp\Big(-\frac{d(x,y)^2}{C't}\Big)dt\leqslant \frac{2A'}{s^2\sqrt{4\delta-\delta^2}}\exp\Big(-\frac{2-\delta}{\sqrt{C'}} sd(x,y)\Big).\]
 When $C'$ gets closed to $4$ and $\delta$ close to $0$, we see $(2-\delta)/\sqrt{C'}$ close to $1$, hence the result.
\end{proof}
\begin{lem}\label{computation2}
	We have
	\[\int_0^\infty e^{-A^2t-B^2/t}dt\leqslant\frac{\sqrt 2}{A^2}e^{-\sqrt 2AB}\]
 For any $0<\varepsilon<4$, we have
 \[\int_0^\infty e^{-A^2t-B^2/t}dt\leqslant\frac{2}{A^2\sqrt{4\varepsilon-\varepsilon^2}}e^{-AB(2-\varepsilon)}.\]
\end{lem}

\begin{proof}
    Denote by
    \[I(A,B) = \int_0^\infty e^{-A^2t-B^2/t}dt.\]
	Change $t=(B/A)x$, we get
	\[I(A,B)=\frac{B}{A}\int_0^\infty e^{-AB(x+x^{-1})}dx=\frac{B}{A}\int_1^\infty (1+\frac{1}{x^2})e^{-AB(x+x^{-1})}dx.\]
	Change $x-x^{-1}=y$, we get
    \[I(A,B)=\frac{B}{A}\int_0^\infty e^{-AB\sqrt{y^2+4}}dy
		\leqslant \frac{B}{A}\int_0^\infty e^{-AB\left(\frac{y}{\sqrt 2}+\sqrt 2\right)}dy
		=\frac{\sqrt 2}{A^2}e^{-\sqrt 2AB}.\]
  For any $0<\varepsilon<4$, we have
  \[\sqrt{y^2+4}\geqslant 2-\varepsilon+\frac{\sqrt{4\varepsilon-\varepsilon^2}}{2}y\]
  Thus
  \[I(A,B) \leqslant \frac{B}{A}e^{-AB(2-\varepsilon)}\int_0^\infty \exp\Big(-AB\frac{\sqrt{4\varepsilon-\varepsilon^2}}{2}y\Big)dy=\frac{2}{A^2\sqrt{4\varepsilon-\varepsilon^2}}e^{-AB(2-\varepsilon)}.\]
\end{proof}

\subsection{The Laplace transform on quotients of homogeneous spaces}

Let $\Gamma\subseteq G$ be a discrete subgroup acting freely on $M$, $X=\Gamma\bs M$. Denote $k_t(x,y)$ the heat kernel on $M$ and $k^\Gamma_t(x,y)$ the heat kernel on $X$ discussed in Section \ref{heat-ker-quo}. We shall prove for all $\Re(s)\gg 0$ and $d_\Gamma(x,y)\geqslant \varepsilon$,
\[\int_0^\infty e^{-st}k^\Gamma_t(x,y)dt=\sum_{\gamma\in\Gamma}\int_0^\infty e^{-st}k_t(\gamma x,y)dt.\]
Here $d_\Gamma(x,y)=\inf_{\gamma\in\Gamma}d(\gamma x,y)$.

To this end, we only need to establish an estimate that guarantees the absolute convergence. 

Let $K\subseteq M$ be a compact set. There is $\delta>0$ such that $\ol B(x,\delta)\cap \ol B(\gamma x,\delta)=\emptyset$ for any $x\in K$ and $\gamma\neq 1$. Then for any $r > 0$, $x\in K$, $y\in M$, we have
\[\#\{\gamma \in \Gamma \mid\gamma x\in B(y,r)\}\leqslant \frac{\vol B(y,r+\delta)}{\vol B(x,\delta)}=\frac{\vol B(x,r+\delta)}{\vol B(x,\delta)}.\]

\begin{prop}\label{Laplace main2}
	Let $\varepsilon>0$, $K\subseteq M$ be a compact set. Then for all $\Re(s) \gg 0$ and $x,y\in K$, $d_\Gamma(x,y)\geqslant\varepsilon$, we have
	\[\sum_{\gamma\in\Gamma}\int_0^\infty e^{-\Re(s)t}|k_t(\gamma x,y)|dt<\infty\]
	and
	\[\int_0^\infty e^{-st}k^\Gamma_t(x,y)dt=\sum_{\gamma\in\Gamma}\int_0^\infty e^{-st}k_t(\gamma x,y)dt.\]
\end{prop}

\begin{proof}
    For simplicity, only prove this for real $s>0$. By Proposition \ref{Laplace main1} there exist constants $A,B>0$ such that
\begin{align*}
	&\sum_{\gamma\in\Gamma}\int_0^\infty e^{-s^2t}|k_t(\gamma x,y)|dt\\
	\leqslant &\frac{A}{s^2}\sum_{\gamma\in\Gamma} \exp(-Bsd(\gamma x,y))\\
	\leqslant &\frac{A}{s^2}\sum_{r=0}^\infty\#\{\gamma\mid\gamma x\in B(y,r+1)-B(y,r)\}\exp(-Bs(r-\varepsilon))\\
	\leqslant &\frac{A}{s^2}\sum_{r=0}^\infty C_1e^{Bs\varepsilon}\exp(C_2r-Bsr)
	=\frac{AC_1e^{Bs\varepsilon}}{s^2(1-e^{C_2-Bs})}
\end{align*}
provided $s>C_2/B$. The last inequality follows from Lemma \ref{ball-estimate}.
\end{proof}

\subsection{The spectral expansion on compact manifolds}

We are going to study Green currents on quotients of homogeneous spaces, for which we restrict to compact case in this paper. However, results below are valid for all compact Riemannian manifolds.

Let $M$ be a \textit{compact} Riemanniann manifold of dimension $n$, $E$ a Hermitian vector bundle, $H$ a generalized Laplacian on $E$ self-adjoint and non-negative. Let $k_t(x,y)$ be the heat kernel. Since $M$ is compact, the spectrum of $H$ on $L^2(M,E)$ is discrete with finite multiplicity, see for example \cite[Proposition 2.36, p.91]{BGV92}.

The following Proposition \ref{left eigenvalue} is a strengthening of \cite[Proposition 2.37, p.91]{BGV92}, which we provide the necessary modifications in the proof. We denote by
\[\pair{x\mid F\mid y},\]
the integral kernel of an integral operator $F$.

The integral kernel of $e^{-tH}$ is $k_t(x,y)$. For each eigenvalue $\lambda$ of $H$, denote by $P_\lambda$ the orthogonal projection to $\lambda$-eigenspace. Then
\[\langle x\mid P_\lambda\mid y\rangle=\sum_i \phi_i(x)\otimes\ol\phi_i(y),\]
where $\phi_i$ form an orthonormal basis of $\lambda$-eigenspace of $H$. It follows that $P_\lambda$ has integral kernel, denoted by $p_\lambda(x,y)$, which is a
smooth function with respect to $x,y$.

\begin{prop}\label{left eigenvalue}
	For $a\geqslant 0$, denote by $P_{[a,\infty)}$ the orthogonal projection of $L^2(M,E)$ to the space of $H$ with eigenvalues $\geqslant a$. For any integer $l\geqslant 0$, and real number $0<\varepsilon<1/2$, there exists a constant $C>0$ such that for all real number $a\geqslant 0$, $t\geqslant 1$, we have
	\[\|\pair{x\mid P_{[a,\infty)}e^{-tH}P_{[a,\infty)}\mid y}\|_l\leqslant Ce^{-(t-2\varepsilon)a}.\]
\end{prop}
\begin{proof}
    We only demonstrate the case $l=0$.

    Since
    \[\pair{x\mid P_{[a,\infty)}e^{-tH}P_{[a,\infty)}\mid y}=k_t(x,y)-\sum_{\lambda_j<a}e^{-t\lambda}p_{\lambda_j}(x,y),\]
    it is an integral operator. Since $P_{[a,\infty)}e^{-tH}P_{[a,\infty)}$ commutes with $e^{-tH}$, the semi-group property implies
	\[\pair{x\mid P_{[a,\infty)}e^{-tH}P_{[a,\infty)}\mid y}=\int_{(z_1,z_2)\in M\times M} k_{\varepsilon/2}(x,z_1)\pair{z_1\mid P_{[a,\infty)}e^{-(t-\varepsilon)H}P_{[a,\infty)}\mid z_2} k_{\varepsilon/2}(z_2,y)dz_1dz_2.\]
	Using the Cauchy inequality (Lemma \ref{integral-calculation}), there is a constant $B$ depending only on $\rank\ E$ such that
	\begin{align*}
		&\|\pair{x\mid P_{[a,\infty)}e^{-t\Delta}P_{[a,\infty)}\mid y}\|_l^2\\
		\leqslant&B\Big(\int_{z\in M} \|k_{\varepsilon/2}(x,z)\|_l^2dz\Big)^2\int_{(z_1,z_2)\in M\times M}|\pair{z_1\mid P_{[a,\infty)}e^{-(t-\varepsilon)H}P_{[a,\infty)}\mid z_2}|^2dz_1dz_2.
	\end{align*}
	The first integral is constant since $\varepsilon$ is fixed. The second integral is the Hilbert-Schmidt norm of $ P_{[a,\infty)}e^{-(t-\varepsilon)H}P_{[a,\infty)}$, given by $\sum_{\lambda\geqslant a}e^{-2(t-\varepsilon)\lambda}$. Now for $t\geqslant 2\varepsilon$,
	\[e^{2ta}\sum_{\lambda\geqslant a}e^{-2(t-\varepsilon)\lambda}=e^{2\varepsilon a}\sum_{\lambda\geqslant a}e^{-2(t-\varepsilon)(\lambda-a)}\leqslant e^{2\varepsilon a}\sum_{\lambda\geqslant a}e^{-2\varepsilon(\lambda-a)}=e^{4\varepsilon a}\sum_{\lambda\geqslant a} e^{-2\varepsilon\lambda}\leqslant e^{4\varepsilon a}\sum_{\lambda}e^{-2\varepsilon\lambda},\]
    The term $\sum_{\lambda}e^{-2\varepsilon\lambda}$ is the trace of $k_{2\varepsilon}(x,y)$, which is finite. Therefore,
 \[\Big(\sum_{\lambda\geqslant a}e^{-2(t-\varepsilon)\lambda}\Big)^{1/2}\leqslant \sqrt Ce^{2\varepsilon a-ta},\quad C=\sum_{\lambda}e^{-2\varepsilon\lambda}.\]
\end{proof}

For $s\in\BC$, consider
\[G^s(x,y)=\Gamma(s)^{-1}\int_0^\infty t^{s-1}\pair{x\mid P_{(0,\infty)}e^{-tH}P_{(0,\infty)}\mid y}dt.\]

The following is standard results for $G^s(x,y)$. The results (1)(2)(3) can be found for example in \cite[Theorem 2.38, p.92]{BGV92}. 

\begin{lem}\label{Green estimate}
	Denote by $n = \dim M$.
	\begin{enumerate}
		\item For $x\neq y$, the integral defining $\Gamma(s)G^s(x,y)$ converges absolutely and is holomorphic for $\Re(s)>0$.
		\item We have
		\[G^s(x,y)=\sum_{\lambda>0}\lambda^{-s}p_\lambda(x,y).\]
		\item When $\Re(s)>n/2$, $G^s(x,y)$ is continuous at $x=y$ .
		\item When $\Re(s)>n/4$, $G^s(x,y)$ is square integrable in variable $y$ and
		\[\int_{y\in M} |G^s(x,y)|^2dy\]
		is continuous in $x$. Here square means Hermitian metric on $E\otimes E$.
	\end{enumerate}
\end{lem}
\begin{proof}
	(1): Because $k_t(x,y)$ is smooth at $t=0$ when $x\neq y$ and the bound in Proposition \ref{left eigenvalue}.
 
    (2): We have
	\[G^s=\Gamma(s)^{-1}\int_0^\infty\sum_{\lambda>0}t^{s-1}e^{-t\lambda}p_\lambda dt=\sum_{\lambda>0}\lambda^{-s}p_\lambda.\]
	
	(3): By Proposition \ref{left eigenvalue}, we only need to consider the integral for $t\leqslant 1$. Since $\Re(s)>0$, $\int_0^1 t^{s-1}k_\infty(x,y)dt$ exists and smooth. We are left to consider $\int_0^1 t^{s-1}k_t(x,y)dt$. For simplicity, assume $s$ is real.
	
	Fix $y$ and consider the $x$ in normal coordinate around $y$. Let $k^N_t(x,y)$ be an approximation, see notation in Theorem \ref{estimate}. Then
	\[\|k_t-k^N_t\|_0\leqslant Ct^{N-n/2+1},\]
	meaning that $\int_0^1 t^{s-1}(k_t-k^N_t)dt$ is continuous.
	
	For $x$ close to $y$, we have $k^N_t(x,y)=(4\pi t)^{-n/2}e^{-d(x,y)^2/4t}\sum_{i=0}^N t^i\Phi_i(x,y)$ (without cut-off function). Since $\Phi_i(x,y)$ are continuous, we need to consider
	\[\int_0^1t^{s-n/2+i-1}e^{-d(x,y)^2/4t}dt.\]
	But now $\int_0^1 t^{s-n/2+i-1}dt$ is finite, and $e^{-d(x,y)^2/4t}$ is continuous in $[0,1]$, hence the result.
	
	(4): For simplicity, assume $s$ is real. We concentrate on the case $n/4<\Re(s)\leqslant n/2$. Denote $\rho=d(x,y)$. Folloinwg the proof in (3), only need to consider
	\[\int_0^1t^{s-n/2+i-1}e^{-\rho^2/4t}dt=C\rho^{2s-n+2i}\int_{\rho^2/4}^\infty u^{-s+n/2-i-1}e^{-u}du\]
	Now the integral $\int_1^\infty$ is roughly $O(\rho^{2s-n})$. Locally in $x$, we have
	\[\rho^{4s-2n}\vol=\rho^{4s-n-1}d\rho dS\]
	where $dS$ is sphere element. Because, $4s-n-1>-1$, it is locally integrable. We are left with
	\[\rho^{2s-n+2i}\int_{\rho^2/4}^1 u^{-s+n/2-i-1}du=\begin{cases}
		\rho^{2s-n+2i}\frac{1-\rho^{-2s+n-2i}}{-s+n/2-i} & s\neq n/2-i\\
		1-\log\rho & s=n/2-i
	\end{cases}\]
	It is clear the case $s=n/2-i$ is square integrable. The other case is roughly $\rho^{2s-n+2i}=O(\rho^{2s-n})$, which is square integrable by above analysis.
\end{proof}

The following Corollary is related to Weyl's law and is well-known.

\begin{cor}\label{weighted sum}
    Let $\{\varphi_k\}_{k\geqslant 1}$ be an orthonormal basis of $L^2(M,E)$ such that $\varphi_k$ is eigenfunction of $H$ with eigenvalue $\lambda_k$ and $\lambda_1\leqslant\lambda_2\leqslant\cdots$. Denote by $r$ the smallest integer such that $\lambda_r\neq 0$. Then for any $l>n/4$ and any $x \in M$, we have
	\[\sum_{k=r}^\infty\lambda_k^{-2l}|\varphi_k(x)|^2<\infty.\]
\end{cor}
\begin{proof}
    We know by Lemma \ref{Green estimate}(4) that $G^l(x,y)$ is square integrable in $y$ and the integral is continuous in $x$, hence 
	\[\sup_{x\in M}\int |G^l(x,y)|^2dy<\infty\]
	Now, for any $m > r$
	\begin{align*}
		0\leqslant&\int_{M}\big|G^l(x,y)-\sum_{k=r}^m\lambda_k^{-l}\varphi_k(x)\otimes\varphi_k(y)^*\big|^2dy\\
		=&\int_M |G^l(x,y)|^2dy-\sum_{k=r}^m\lambda_k^{-2l}|\varphi_k(x)|^2
	\end{align*}
	where we use $\int_M G^l(x,y)\varphi_k(y)dy=\lambda_k^{-l}\varphi_k(x)$. This shows
	\[\sum_{k=r}^\infty\lambda_k^{-2l}|\varphi_k(x)|^2\leqslant \int_M |G^l(x,y)|^2dy<\infty\]
\end{proof}

We reach the main theorem of this section.

\begin{thm}\label{meromorphic estimate}
	We have the following.
	\begin{enumerate}
		\item For any $a\geqslant 0$, $L(k_t(x,y))(s)$ has a meromorphic continuation for $\Re(s)>-a/2$ and $x\neq y$ as
		\[L(k_t(x,y))(s)=\sum_{\lambda<a}\frac{1}{s+\lambda}p_\lambda(x,y)+L\Big(\sum_{\lambda\geqslant a} e^{-t\lambda}p_\lambda(x,y)\Big)(s)\]
		The term
		\[L\Big(\sum_{\lambda\geqslant a} e^{-t\lambda}p_\lambda(x,y)\Big)(s)\]
		is holomorphic in $\Re(s)>-a/2$ for $x\neq y$.
		\item For any integer $l> n/2-1$, we have
			\begin{align*}
				&L(k_t(x,y))(s)-\sum_{j=1}^l\frac{(s-z)^{j-1}}{(j-1)!}\frac{d^{j-1}}{dz^{j-1}} L(k_t(x,y))(z)\\
				=&\sum_{\lambda} \frac{(-1)^l(s-z)^l}{(s+\lambda)(z+\lambda)^l}p_\lambda(x,y)
				=\sum_{i=1}^\infty \frac{(-1)^l(s-z)^l}{(s+\lambda_i)(z+\lambda_i)^l}\varphi_i(x)\otimes \varphi_i(y)^*.
			\end{align*}
	Here $\varphi_i$ is an orthonormal basis of $H$ with eigenvalue $\lambda_i$, $\lambda_1\leqslant\lambda_2\leqslant\cdots$. The summation 
    \begin{equation}\label{equation1}
        \sum_{i=1}^\infty \frac{(-1)^l(s-z)^l}{(s+\lambda_i)(z+\lambda_i)^l}\varphi_i(x)\otimes \varphi_i(y)^*
    \end{equation}
    converges absolutely and locally uniformly for all $x,y\in M$ when $s$ and $z$ are bounded away from the set $\{-\lambda\mid\lambda\text{ is eigenvalue of }H\}$.
	\end{enumerate}
\end{thm}
\begin{proof}
	 (1): It is clear
	 \[L\Big(\sum_{\lambda<a}e^{-t\lambda}p_\lambda\Big)=\sum_{\lambda<a}\frac{1}{s+\lambda}p_\lambda.\]
	 
	 Fix $a\geqslant 0$. We have
	 \[L\Big(\sum_{\lambda\geqslant a} e^{-t\lambda}p_\lambda(x,y)\Big)(s)=\int_0^1e^{-st}(\sum_{\lambda\geqslant a} e^{-t\lambda}p_\lambda)dt+\int_1^\infty e^{-st}(\sum_{\lambda\geqslant a} e^{-t\lambda}p_\lambda)dt.\]
	 By Proposition \ref{left eigenvalue}, the second integral $\int_1^\infty$ is bounded by
	 \[C\int_1^\infty e^{-\Re(s)t}e^{-(t-\varepsilon_1)a}dt \leq
     \frac{Ce^{\varepsilon_1 a}}{\Re(s)+a}.\]
     for some $1>\varepsilon_1>0$ and $C>0$. Therefore it is holomorphic in $\Re(s)>-a$. The first integral $\int_0^1$ equals
	 \[\int_0^1e^{-st}\Big(k_t(x,y)-\sum_{\lambda<a}e^{-t\lambda}p_\lambda(x,y)\Big)dt.\]
	 Here $p_\lambda$ is smooth and $k_t(x,y)$ is smooth when $d(x,y)\geqslant\varepsilon$ for every $\varepsilon>0$, hence is holomorphic as well.
	 
	 (2): By Corollary \ref{weighted sum} and Cauchy inequality, when $s$ and $z$ stay in a compact set away from the set $\{-\lambda\mid\lambda\text{ is eigenvalue of }H\}$,
	 \[\Big(\sum_{i=1}^\infty \frac{|s-z|^l}{|s+\lambda_i||z+\lambda_i|^l}|\varphi_i(x)\otimes\varphi_i(y)|\Big)^2\leqslant C\Big(\sum_{i=1}^\infty \frac{|\varphi_i(x)|^2}{(1+\lambda_i)^{l+1}}\Big)\Big(\sum_{i=1}^\infty\frac{|\varphi_i(y)|^2}{(1+\lambda_i)^{l+1}}\Big)<\infty.\]
     This shows equation (\ref{equation1}) converges absolutely and defines a meromorphic function. By the following Lemma \ref{computation1}, we only need to show
	 \[L(\sum_{\lambda\geqslant N}e^{-t\lambda}p_\lambda)(s)-\sum_{j=1}^l\frac{(s-z)^{j-1}}{(j-1)!}\frac{d^{j-1}}{dz^{j-1}} L(\sum_{\lambda\geqslant N}e^{-t\lambda}p_\lambda)(z)\]
	 approaches $0$ when $N\to \infty$.
	 
	 Fix $a\geqslant 0$ and consider $\Re(s)>-a$. Break the Laplace transform to integral in $0\leqslant t\leqslant 1$ and $1\leqslant t<\infty$. The integral in $1\leqslant t<\infty$ of $L(\sum_{\lambda\geqslant a}e^{-t\lambda}p_\lambda)(s)$ is
	 \[\sum_{\lambda\geqslant N}\int_1^\infty|e^{-st}e^{-t\lambda}p_\lambda|dt=\sum_{\lambda\geqslant N}\frac{e^{-(\Re(s)+\lambda)}}{\Re(s)+\lambda}|p_\lambda|=\sum_{\lambda\geqslant N}\frac{\lambda^{l+1}e^{-(\Re(s)+\lambda)}}{\Re(s)+\lambda}\cdot\frac{|p_\lambda|}{\lambda^{l+1}}\leqslant \frac{Ce^{-\Re(s)}}{\Re(s)+N}\sum_{\lambda\geqslant N}\frac{|p_\lambda|}{\lambda^{l+1}}.\]
	 Here we use the fact that $\sup_{x\geqslant 0}\{x^{l+1}e^{-x}\}<\infty$. By Corollary \ref{weighted sum} and Cauchy inequality, we have $\sum_{\lambda>0}\lambda^{-l-1}|p_\lambda|<\infty$, hence
	 \begin{equation}\label{equation2}
	     \lim_{N\to\infty}\sum_{\lambda\geqslant N}\frac{|p_\lambda|}{\lambda^{l+1}}=0
	 \end{equation}
	 This shows for all $x,y\in M$,
	 \[\lim_{N\to\infty}\int_1^\infty e^{-st}\sum_{\lambda\geqslant N}e^{-t\lambda}p_\lambda(x,y)dt=0\]
    The integral in $1\leqslant t<\infty$ of $\sum_{j=1}^l\frac{(s-z)^{j-1}}{(j-1)!}\frac{d^{j-1}}{dz^{j-1}} L(\sum_{\lambda\geqslant a}e^{-t\lambda}p_\lambda)(z)$ is analysed similarly. We now consider the integral for $t\leqslant 1$.
    
    When $t\to 0$, we have
    \begin{align*}
    	e^{-st}-\sum_{j=1}^l\frac{(s-z)^{j-1}}{(j-1)!}\frac{d^{j-1}}{dz^{j-1}}e^{-zt}=&e^{-st}-\sum_{j=1}^l\frac{(s-z)^{j-1}}{(j-1)!}(-t)^{j-1}e^{-zt}\\
    	=&e^{-st}-(e^{(z-s)t}+O(t^l))e^{-zt}\\
    	=&O(t^l)
    \end{align*}
    Therefore, when $s$ and $z$ in a compact set away from the set $\{-\lambda\mid\lambda\text{ is eigenvalue of }H\}$,
    \begin{align*}
    	&\Big|\int_0^1e^{-st} \Big(\sum_{\lambda\geqslant N}e^{-t\lambda}p_\lambda\Big)dt-\sum_{j=1}^l\frac{(s-z)^{j-1}}{(j-1)!}\frac{d^{j-1}}{dz^{j-1}} \int_0^1e^{-zt}\Big(\sum_{\lambda\geqslant N}e^{-t\lambda}p_\lambda\Big)dt\Big|\\
    	\leqslant& C\sum_{\lambda\geqslant N}\int_0^1 t^le^{-\lambda t}|p_\lambda|dt\\
    	\leqslant & C\sum_{\lambda\geqslant N}\frac{|p_\lambda|}{\lambda^{l+1}}.
    \end{align*}
    By equation (\ref{equation2}), we see for all $x,y\in M$,
    \[\lim_{N\to\infty}\int_0^1e^{-st} \Big(\sum_{\lambda\geqslant N}e^{-t\lambda}p_\lambda(x,y)\Big)dt-\sum_{j=1}^l\frac{(s-z)^{j-1}}{(j-1)!}\frac{d^{j-1}}{dz^{j-1}} \int_0^1e^{-zt}\Big(\sum_{\lambda\geqslant N}e^{-t\lambda}p_\lambda(x,y)\Big)dt=0.\]
    
    These together conclude the statement.
\end{proof}

\begin{lem}\label{computation1}
	\[L(\sum_{\lambda<a}e^{-t\lambda}p_\lambda)(s)-\sum_{j=1}^k\frac{(s-z)^{j-1}}{(j-1)!}\frac{d^{j-1}}{dz^{j-1}} L(\sum_{\lambda<a}e^{-t\lambda}p_\lambda)(z)=\sum_{\lambda<a} \frac{(-1)^k(s-z)^k}{(s+\lambda)(z+\lambda)^k}p_\lambda\]
\end{lem}
\begin{proof}
	This follows from
	\[\frac{1}{s+\lambda}-\sum_{j=1}^k\frac{(s-z)^{j-1}}{(j-1)!}\frac{d^{j-1}}{dz^{j-1}}\Big(\frac{1}{z+\lambda}\Big)=\frac{(-1)^k(s-z)^k}{(s+\lambda)(z+\lambda)^k}.\]
\end{proof}

\section{The proof of Theorem \ref{thm-main-local} and \ref{thm-main-global}}

Firstly, we consider the local theory (Theorem \ref{thm-main-local}). 

Denote $X=G/K$ and $E=\Lambda^{p,q}T^*X$. Here we denote the complex dimension of $X$ to be $n$. We are concerned with true Laplacian $\Delta=dd^*+d^*d$, which is self-adjoint and non-negative. Consider
\[m_s(x,y)=\Lambda L(k_t(x,y))(s^2-\rho_0^2).\]
For $x\neq y$ and $\Re(s^2-\rho_0^2)>0$, the Laplace transform
defining $m_s(x,y)$ converges absolutely by
Proposition \ref{Laplace main1}, applied with the positive real
parameter $\sqrt{\Re(s^2-\rho_0^2)}$.

The same argument gives holomorphy in $s$ on
$\Re(s^2-\rho_0^2)>0$. Indeed, on each compact subset of this
domain, $\Re(s^2-\rho_0^2)$ has a positive lower bound, so the
Laplace integral is locally uniformly dominated for $x\neq y$.

Put $z=s^2-\rho_0^2$. On the product we have
$\Lambda=\Lambda_x+\Lambda_y$. By the K\"ahler identities,
$\Delta_x$ commutes with $\Lambda_x$, and it also commutes
with $\Lambda_y$. Hence, for $0<a<T$, the heat equation gives
\[
  (\Delta_x+z)\Lambda\int_a^T e^{-zt}k_t(x,y)\,dt
  =\Lambda\bigl(e^{-za}k_a(x,y)-e^{-zT}k_T(x,y)\bigr).
\]
On compact subsets of $x\neq y$, the first term on the right
tends uniformly to zero as $a\to0$ by Theorem~\ref{estimate}(2).
The second tends uniformly to zero as $T\to\infty$ by
Theorem~\ref{Gauss-bound3}, since $\Re z>0$.
Passing to the limit in distributions gives
$(\Delta_x+z)m_s=0$ off the diagonal.
By self-adjointness, the heat kernel also satisfies the heat
equation in $y$, so the same argument gives $(\Delta_y+z)m_s=0$.
Elliptic regularity for $\Delta_x+\Delta_y+2z$ now shows that
$m_s$ is smooth off the diagonal.

Next turn to the short-distance behavior. First note that $d(a_0,a_u)=\|u\|$ because exponential map on torus is geodesic. Note that from Theorem \ref{Gauss-bound3},
\[\int_1^\infty e^{-(s^2-\rho_0^2)t}k_t(x,y)dt,\]
is bounded for $\Re(s^2 - \rho_0^2) > 0$ for all $x,y$. Hence we are only concerned with the behavior of
\[\int_0^1 e^{-(s^2-\rho_0^2)t}k_t(x,y)dt.\]
To this end, by Theorem \ref{estimate}(2), we may replace $k_t(x,y)$ by $k^N_t(x,y)$. Change to normal coordinate at $x$, we have $d(x,y)=|x-y|$. Let us firstly analyze the singularity when $\rho=|x-y|\to 0$.

\begin{lem}\label{lem-radial-integral}
    Consider the integral
    \[A_m(\rho)=\int_0^1t^{m}e^{-\rho^2/4t}dt,\quad m\geqslant -n.\]
    When $\rho\to 0$, we have the following asymptotic behavior.
    \begin{enumerate}
	\item Case $m<-1$, $A_m(\rho)=O(\rho^{2m+2})$.
	\item Case $m=-1$, $A_{-1}(\rho)=2\log(1/\rho) + O(1)$.
        \item Case $m>-1$, $A_m(\rho)=O(1)$.
    \end{enumerate}
    In particular, the most singular case happens at $m=-n$.
\end{lem}
\begin{proof}
    Change $\rho^2/4t=u$, the integral is, up to constant multiple,
    \[\rho^{2m+2}\int_{\rho^2/4}^\infty u^{-m-2}e^{-u}du.\]
    
    (1) When $m<-1$, we have $-m-2>-1$, hence $\int_0^\infty u^{-m-2}e^{-u}du$ exists. Thus the integral becomes
    \begin{align*}
        \rho^{2m+2}\Big(\int_0^\infty-\int_0^{\rho^2/4}\Big)=&O(\rho^{2m+2})+O\Big(\rho^{2m+2}\int_0^{\rho^2/4}u^{-m-2}du\Big)\\
        =&O(\rho^{2m+2})+O(1)=O(\rho^{2m+2}).
    \end{align*}

    (2) When $m=-1$. We have
    \[\int_{\rho^2/4}^\infty u^{-1}e^{-u}du=\int_1^\infty u^{-1}e^{-u}du+\int_{\rho^2/4}^1u^{-1}(e^{-u}-1)du+\int_{\rho^2/4}^1 u^{-1}du.\]
       The first two integrals have finite limits as $\rho\to0$. The last integral equals $2\log(1/\rho)+\log 4$.

    (3) When $m>-1$. The integral becomes
    \[\rho^{2m+2}\Big(\int_{\rho^2/4}^1+\int_1^\infty\Big)\leqslant\rho^{2m+2}\int_{\rho^2/4}^1u^{-m-2}du+O(1)=O(1).\]
\end{proof}

Put $\rho=d(x,y)$. The terms of order $t$ and higher in the
heat parametrix contribute $O_s(A_{1-n}(\rho))$ after integration.
The same bound applies when we replace $e^{-(s^2-\rho_0^2)t}$
by $1$ in the leading term, since
$e^{-(s^2-\rho_0^2)t}-1=O_s(t)$ for $0<t\leqslant1$.
By Lemma~\ref{lem-radial-integral}, this error is $O_s(1)$
if $n=1$, $O_s(1+|\log\rho|)$ if $n=2$, and
$O_s(\rho^{-2n+4})$ if $n\geqslant3$.
We now compute the leading scalar integral.

\begin{lem}\label{lem-leading-coefficient}
    Consider
    \[A(\rho)=\int_0^1 (4\pi t)^{-n}e^{-\rho^2/4t}dt.\]
    \begin{enumerate}
        \item If $n=1$, then
        \[\lim_{\rho\to 0}\left(A(\rho)+\frac{\log\rho}{2\pi}\right)\]
        exists and is finite.
        \item If $n\geqslant 2$, then
        \[\lim_{\rho\to 0}\left(A(\rho)-\frac{\Gamma(n-1)}{4\pi^n}\rho^{-2n+2}\right)\]
        exists and is finite.
    \end{enumerate}
\end{lem}
\begin{proof}
    Change $\rho^2/4t=u$, we see
    \[A(\rho)=\frac{\rho^{-2n+2}}{4\pi^n}\int_{\rho^2/4}^\infty u^{n-2}e^{-u}du.\]
    \begin{enumerate}
	\item When $n=1$. We see
	\[A(\rho)=\frac{1}{4\pi}\int_1^\infty u^{-1}e^{-u}du+\frac{1}{4\pi}\int_{\rho^2/4}^1u^{-1}(e^{-u}-1)du+\frac{1}{4\pi}\int_{\rho^2/4}^1 u^{-1}du.\]
 The first and second integral has a limit when $\rho\to 0$, and the third integral equals $(\log 2-\log\rho)/(2\pi)$. Thus
 \[\lim_{\rho\to 0}A(\rho)+\frac{\log\rho}{2\pi}\]
 exists and is finite.
\item When $n\geqslant 2$. We see
\[
\begin{aligned}
 A(\rho)-\frac{\Gamma(n-1)}{4\pi^n}\rho^{-2n+2}
 &=-\frac{\rho^{-2n+2}}{4\pi^n}
       \int_0^{\rho^2/4}u^{n-2}e^{-u}\,du \\
 &=-\frac{1}{(4\pi)^n}\int_0^1 v^{n-2}e^{-\rho^2v/4}\,dv
 \longrightarrow -\frac{1}{(4\pi)^n(n-1)}.
\end{aligned}
\]
\end{enumerate}
\end{proof}

Using the identification in Remark~\ref{two way} and summing over
all bidegrees, we also write $\Phi_j(x,y)$ for the differential
form corresponding to the $j$-th heat coefficient.

\begin{prop}\label{ms-asymptotic}
Consider the asymptotic behavior of $m_s(x,y)$ when $\Re(s^2 - \rho_0^2) > 0$.
    \begin{enumerate}
    \item If $n=1$, then
    \[\lim_{d(x,y)\to 0}\left(m_s(x,y)+\frac{\log d(x,y)}{2\pi}\Lambda\Phi_0(x,y)
    \right)\]
    exists and is finite.
    \item If $n=2$, then, as $d(x,y)\to0$,
    \[
\begin{aligned}
    m_s(x,y)
    ={}& \frac{d(x,y)^{-2}}{4\pi^2}\,\Lambda\Phi_0(x,y) \\
       &+\frac{1}{8\pi^2}\log\frac{1}{d(x,y)}\,
         \Lambda\bigl(\Phi_1(x,y)
                -(s^2-\rho_0^2)\Phi_0(x,y)\bigr)
         +O(1).
\end{aligned}
  \]
   \item If $n\geqslant 3$, then
    \[m_s(x,y)-\frac{\Gamma(n-1)}{4\pi^n}d(x,y)^{-2n+2}\Lambda\Phi_0(x,y)=O(d(x,y)^{-2n+4}), \quad 
    d(x,y) \ra 0.\]
\end{enumerate}
\end{prop}
\begin{proof}
The integral over $t\geqslant1$ is continuous near the diagonal
by Theorem~\ref{Gauss-bound3} and dominated convergence.
For $0<t\leqslant1$, choose $N$ large enough in
Theorem~\ref{estimate}(2) that the integrated remainder is
continuous. Multiplying the parametrix by $e^{-(s^2-\rho_0^2)t}$
gives the first two coefficients
\[
    \Phi_0(x,y),\qquad
    \Phi_1(x,y)-(s^2-\rho_0^2)\Phi_0(x,y).
\]
Lemma~\ref{lem-leading-coefficient} gives the contribution of
the first coefficient. For $n=1$, the remaining integrands are
bounded near $t=0$, so their integrals extend continuously across
the diagonal. For $n=2$, the second coefficient is multiplied by
$(4\pi)^{-2}A_{-1}(\rho)$. Lemma~\ref{lem-radial-integral}
gives the stated logarithm, and the terms of order $t^2$ and
higher have bounded integrals. For $n\geqslant3$, all terms
after the first contribute $O_s(1+A_{1-n}(\rho))$, which is
$O_s(\rho^{-2n+4})$ by Lemma~\ref{lem-radial-integral}.
Applying $\Lambda$ proves the proposition.
\end{proof}

To deduce the short-distance behavior in Theorem~\ref{thm-main-local},
we identify $\Phi_0$ in the homogeneous frame. At $o=eK$ the leading
operator coefficient is the identity on $\bigwedge\fp_\BC^*$.
Under Remark~\ref{two way}, its form kernel is $b^*\Vol_G$.
Indeed, for an oriented orthonormal coframe $e^1,\ldots,e^{2n}$
at $o$, the form representing the identity in the tangent-space
model is
\[
    \bigwedge_{j=1}^{2n}(\pr_1^*e^j-\pr_2^*e^j)
      = b^*(e^1\wedge\cdots\wedge e^{2n})=b^*\Vol_G=\Psi.
\]

For $u\in\fa_+$ near zero, left translation by $a_u$ identifies
$\fp$ with $T_{a_uK}(G/K)$. Along $t\mapsto a_{tu}K$ this
identification is parallel transport: $t\mapsto a_{tu}$ is
horizontal for the canonical connection, which is the Levi-Civita
connection on the symmetric space $G/K$. The leading heat
coefficient is parallel transport times the inverse square root
of the Riemannian volume density in normal coordinates. This
density is $1+O(\norm{u}^2)$. Thus, in the homogeneous frame,
\[
    \Lambda\Phi_0(o,a_uK)=\Lambda\Psi+O(\norm{u}^2).
\]
Since $d(o,a_uK)=\norm{u}$, the error made by replacing
$\Lambda\Phi_0(o,a_uK)$ by $\Lambda\Psi$ in the leading term
tends to zero for $n=1$, is bounded for $n=2$, and is
$O(\norm{u}^{-2n+4})$ for $n\geqslant3$.
Proposition~\ref{ms-asymptotic} now gives the three short-distance
estimates in Theorem~\ref{thm-main-local}.

For the long-distance estimate, put $\sigma=\Re(s^2-\rho_0^2)>0$.
Since $\Lambda$ has constant operator norm on the product,
\[
    \norm{m_s(x,y)}
    \leqslant \norm{\Lambda}_{\mathrm{op}}
        \int_0^\infty e^{-\sigma t}\norm{k_t(x,y)}\,dt.
\]
For $d(x,y)\geqslant\varepsilon$, Proposition \ref{Laplace main1},
applied with the positive real parameter $\sqrt{\sigma}$, gives
\[
    \norm{m_s(x,y)}
    \leqslant \frac{C_{\varepsilon,B}}{\sigma}
        \exp\bigl(-B\sqrt{\sigma}\,d(x,y)\bigr).
\]
Taking $x=eK$ and $y=a_uK$ gives the assertion, since
$d(eK,a_uK)=\norm{u}$.

It remains to prove uniqueness. Let $h_s$ be the difference of
two families satisfying the stated conditions. Fix $y\in G/K$
and write $r=d(x,y)$. By diagonal $G$-invariance and the Cartan
decomposition, the short-distance estimates give
\[
    \norm{h_s(x,y)}=
    \begin{cases}
       O_s(1), & n=1,\\
       O_s(1+|\log r|), & n=2,\\
       O_s(r^{4-2n}), & n\geqslant3.
    \end{cases}
\]
In particular, $h_s(\cdot,y)$ is locally integrable. We claim that
\[
    (\Delta_x+s^2-\rho_0^2)h_s(\cdot,y)=0
\]
also holds across $x=y$ in the sense of distributions.

For $n\geqslant2$, test the equation against a smooth compactly
supported form multiplied by a cutoff which vanishes on
$r\leqslant\varepsilon$ and equals one on $r\geqslant2\varepsilon$.
Its first and second derivatives are respectively
$O(\varepsilon^{-1})$ and $O(\varepsilon^{-2})$. Since the
annulus has volume $O(\varepsilon^{2n})$, the cutoff errors are
$O_s(\varepsilon^2(1+|\log\varepsilon|))$ if $n=2$ and
$O_s(\varepsilon^2)$ if $n\geqslant3$. They tend to zero.
For $n=1$, $h_s$ is a bounded scalar solution on a punctured
disc. The removable singularity theorem for the scalar elliptic
equation gives the claim in this case. Elliptic regularity now
shows that $h_s(\cdot,y)$ is smooth across $y$.

Choose $c>0$ such that $\vol B(y,R)=O(e^{cR})$ for $R\geqslant1$.
For real $s$ with $|s|$ sufficiently large, the long-distance
estimate, with any fixed $0<B<1$, gives
\[
    2B\sqrt{s^2-\rho_0^2}>c,\qquad
    h_s(\cdot,y)\in L^2(G/K).
\]
Since the Hodge Laplacian on the complete manifold $G/K$ is
self-adjoint and nonnegative, the equation above implies
$h_s(\cdot,y)=0$. Finally, each of the two connected components
of $\{s\in\BC:\Re(s^2-\rho_0^2)>0\}$ contains a real half-line
on which $|s|$ is sufficiently large. Holomorphy and the identity
theorem therefore give $h_s(x,y)=0$ throughout the stated domain.

Next, we consider the global theory (Theorem \ref{thm-main-global}). 
We know from Proposition \ref{Laplace main2} that $G_s(x,y)$ converges for $\Re(s^2 - \rho_0^2) \gg 0$. 
Near a point of the diagonal, choose lifts to the same sufficiently small neighbourhood. The terms with $\gamma\neq1$ form a locally
uniformly convergent series by Theorem~\ref{thm-main-local} and the orbit count in the proof of Proposition \ref{Laplace main2}. By asymptotic behavior Proposition \ref{ms-asymptotic}, $m_s(x,y)$ is locally integrable, hence $m_s(x,y)$ and $G_s(x,y)$ define currents. Since $\Lambda=\Lambda_x+\Lambda_y$ on $X^2$ and $\Lambda$ is
its own transpose for the wedge pairing, the form kernel
$\Lambda k_t^\Gamma$ represents
$\Lambda e^{-t\Delta}+e^{-t\Delta}\Lambda=2\Lambda e^{-t\Delta}$. We have
\begin{align*}
    &\int_X G_s(x,\cdot)\wedge (\rho_0^2-s^2-\Delta)\varphi\\
    =&2\Lambda\int_0^\infty e^{-(s^2-\rho_0^2)t}e^{-t\Delta}(\rho_0^2-s^2-\Delta)\varphi dt\\
    =&2\Lambda e^{(\rho_0^2-s^2-\Delta)t}\varphi\mid_{t=0}^\infty=-2\Lambda \varphi
\end{align*}
The boundary term at infinity vanishes since $\Re(s^2-\rho_0^2)>0$ and $\Delta$ is nonnegative.
Applying Theorem \ref{meromorphic estimate} in the variable
$s^2-\rho_0^2$ and using the form-kernel convention of
Remark~\ref{two way} gives \eqref{equ-intro-spec}, understood as
an identity of meromorphic families.
The operator $\delta_{s_1,j}$ acts in $s$ and is evaluated at $s=s_2$.

Since $X$ is assumed to be compact, the meromorphic continuation of $G_s(x,y)$ follows from Theorem \ref{meromorphic estimate}. Note here that
\[\Big(\frac{1}{2s}\frac{d}{ds}\Big)f(s^2-\rho_0^2)=f'(s^2-\rho_0^2).\]

Lastly, from the meromorphic continuation, we see
\[G_s(x,y)=\Lambda\int_0^\infty e^{-(s^2-\rho_0^2)t}(k_t^\Gamma(x,y)-k_\infty^\Gamma(x,y))dt+\frac{\Lambda k_\infty^\Gamma(x,y)}{s^2-\rho_0^2}.\]
The first term is holomorphic near $s=\rho_0$, see the estimate in Proposition \ref{left eigenvalue} or the following Theorem \ref{thm-hein} of Hein.The coefficient $\Lambda k_\infty^\Gamma$ is nonzero, since the
operator it represents sends the harmonic form $\omega$ to $2n$. Thus, $G_s(x,y)$ has a simple pole at $s = \rho_0$ and the residue at $s=\rho_0$ is
\[\frac{\Lambda k_\infty^\Gamma(x,y)}{2\rho_0}.\]
Hence, by the definition of $G$,
\[
    G=-i\Lambda\int_0^\infty (k_t^\Gamma-k_\infty^\Gamma) dt.
\]

The fact that the current $G(x,y)$ is a harmonic Green current follows from the following
result of Hein \cite[Theorem 3.3]{Hei01}. In fact, 
arbitrary compact K\"{a}hler manifolds are considered in \cite{Hei01}.

\begin{thm}[Hein]\label{thm-hein} 
        We have the following
	\begin{enumerate}
	\item $k_\infty^\Gamma$ exists and is harmonic. 
	\item The integral defining the Laplace transform
	\[L(\Lambda(k_t^\Gamma - k_\infty^\Gamma))(s)\]
	is absolutely convergent for $x\neq y$ and $\Re(s)>-\lambda/2$. Here, $\lambda$
 is the first positive eigenvalue of $\Delta$ on $X$.
	\item Denote by     
	\[g=-iL(\Lambda(k_t^\Gamma-k_\infty^\Gamma))(0).\]
	Then $g\in A^{n-1,n-1}(X^2\setminus\Delta X)$ and
	\[\partial\bar{\partial} g = \delta_\Delta - \omega_\Delta.\]
	In particular, $g$ is a harmonic Green current for $\Delta$. 
	\end{enumerate}
\end{thm}
\begin{proof}[Sketch of the proof]

Here, for the convenient of the readers, we sketch the proof.

Denote by $P$ the orthogonal projection to positive eigenvalues of $\Delta$ in $L^2(X)$. Then \cite[Proposition 2.37]{BGV92}  says for any $l\geqslant 0$ and $t \geqslant 1$, we have
\[\|\pair{x\mid Pe^{-t\Delta}P\mid y}\|_l\leqslant C(l)e^{-t\lambda/2}\]
where $\|\cdot\|_l$ is supreme norm of derivatives up to $l$, and $\lambda$ is the first positive eigenvalue of $\Delta$.

(1): Since $e^{-t\Delta}=(1-P)+Pe^{-t\Delta}P$ and $\lim_{t\to\infty}Pe^{-t\Delta}P=0$, we see that $k_\infty^\Gamma$ is the integral kernel of the operator $1-P$. This means $k^\Gamma_\infty(x,y)=\sum_i\varphi_i(x)\overline\varphi_i(y)$, where $\varphi_i(x)$ forms an orthonormal basis of $0$ eigenvalue of $\Delta$. Therefore $k^\Gamma_\infty$ is harmonic.

(2) For $t\geqslant1$, the preceding estimate gives absolute
convergence of the Laplace integral for $\Re(s)>-\lambda/2$.
For $0<t\leqslant1$ and $x\neq y$, the small-time off-diagonal
heat kernel estimate gives convergence for every $s\in\BC$.

(3) Put $U=\int_0^\infty(k_t^\Gamma-k_\infty^\Gamma)\,dt$.
The heat equation in both variables gives
$k_t^\Gamma=e^{-t\Delta_{X^2}/2}\delta_{\Delta X}$.
Hence $k_\infty^\Gamma=\omega_{\Delta X}$, the current $U$ is
$d$-closed and of type $(n,n)$, and
\[
    \Delta_{X^2}U=2(\delta_{\Delta X}-k_\infty^\Gamma).
\]
The K\"ahler identities give
$\Delta_{X^2}U=-2i\,\partial\bar\partial\Lambda U$.
Since $g=-i\Lambda U$, this proves the required Green equation.
Elliptic regularity gives smoothness off the diagonal. 
\end{proof}

\section{Distributions for archimedean local heights}

\subsection{Coherent distributions}\label{sec-coherent}

Let $G$ be a reductive group over a number field $F$. Fix a minimal parabolic subgroup $P_0$ of $G$ and
a Levi subgroup $M_0$ of $P_0$.
Let $S$ be a finite set of places in $F$ containing all the archimedean
places and bad places of $G$. Denote by $\CH^{(S)}$ the unramified Hecke algebra of $G(\BA^{(S)})$
with respect to a  hyperspecial maximal subgroup of $G(F_v)$ for every $v \not\in S$.

Let $P = MN$ be a standard parabolic subgroup of $G$ with $M$ its standard Levi subgroup.
Denote by $\fa_M^* = X(M)_F \otimes_\BZ \BR$ where $X(M)_F = \Hom_{F}(M,\BG_m)$. Denote by
$X_M$ the group of continuous unramified characters on $M(\BA)$, that is, the group of
continuous homomorphisms from $M(\BA)$ to $\BC^\times$ which are trivial on $M(\BA)^1$.
Here, $M(\BA)^1 = \bigcap_{\lambda \in X(M)_F} \ker|\lambda|$ where $|\lambda|$ is the
induced character on $M(\BA)$ from $\lambda$. We shall identify $X_M$ with $(\fa_M)_\BC^*$ via
the following isomorphism
\[(\fa_M)_\BC^* \stackrel{\sim}{\lra} X_M, \quad  \lambda \mapsto \left( m \mapsto |\lambda|(m) \right).\]
The group $X_M$ acts on the space of cuspidal automorphic representations on $M(\BA)$ by
twisting $\lambda \circ \pi = |\lambda| \otimes \pi$.

Let $\pi$ be a cuspidal automorphic representation on $M(\BA)$. Denote by
$I_P^G \pi$ the parabolic induction of $\pi$ to $G(\BA)$.

\begin{defn}\label{defn-sep}
A distribution $J$ on $\CH^{(S)}$ is called {\em separable}  if it is of the form
\[f^{(S)} \mapsto
\sum_{(M,\pi) \in \fX} \int_{A_\pi} g_\pi(\lambda) \tr I_P^G (\lambda \circ \pi)^{(S)}(f^{(S)})d\lambda.\]
Here, $\fX$ is a countable set with $M$ a standard Levi of $G$ and $\pi$ a unitary cuspidal automorphic representation
on $M(\BA)$, $\pi$  which is unramified outside $S$.
Moreover, for each $(M,\pi) \in \fX$,
\begin{itemize}
\item $A_\pi$ is a subspace of  $i\fa_M^*$. Require the set $\fX$ satisfy that
if $(M_i,\pi_i) \in \fX$, $i=1,2$ and $\pi_1 \not= \pi_2$, then for any $\lambda_i \in A_{\pi_i}$, $i=1,2$,
there is no subquotient of $I_{P_1}^G (\lambda_1 \circ \pi_1)^{(S)}$ and $I_{P_2}^G (\lambda_2 \circ \pi_2)^{(S)}$
in common.
\item $g_\pi$ is a continuous function on $A_\pi$ depending only on the isomorphism class of
$I_P^G (\lambda \circ \pi)^{(S)}$ such that
\[\sum_{(M,\pi) \in \fX} \int_{A_\pi} |g_\pi(\lambda)| d\lambda < \infty.\]
\end{itemize}
\end{defn}

The following theorem gives the uniqueness of $g_\pi$ for separable distributions.

\begin{thm}[Principle of independence of characters, See \cite{LR00} Section 10] Let $J$ be a separable
	distribution on the spherical Hecke algebra $\CH^{(S)}$. If $J = 0$, then
	$g_\pi = 0$ for any $\pi$ with $(M,\pi) \in \fX$.
\end{thm}

\begin{defn}[Coherence with respect to Hom-spaces] \label{defn-coherent-Hom}
   Let $(H_1,H_2)$ be two reductive subgroups of $G$. A distribution $J$ on $\CH^{(S)}$ is
   called {\em $(H_1,H_2)$-coherent} with respect to $\Hom$-spaces if 
   \begin{itemize}
   \item it is separable, say,
   \[J\left( f^{(S)} \right) = \sum_{(M,\pi) \in \fX} \int_{A_\pi} g_\pi(\lambda) 
   \tr I_P^G (\lambda \circ \pi)^{(S)}(f^{(S)})d\lambda, \quad f^{(S)} \in \CH^{(S)}\]
   as above. 
   \item only distinguished representations occur in the above spectral expansion of $J$.
    Precisely, for any $(M,\pi) \in \fX$, if $g_\pi \not= 0$, then there exists $\lambda \in A_\pi$ 
    and cuspidal automorphic representation $\pi'$ on $M(\BA)$ with $I_P^G(\lambda \circ \pi')^{(S)} \cong 
    I_P^G(\lambda \circ \pi)^{(S)}$ such that for some $i=1,2$, 
    \[\Hom_{H_i(\BA)}\left(I_P^G(\lambda \circ \pi'),\BC \right) \not= 0.\]
   \end{itemize}
   Denote by $\CH^{(S),*,\coh}_0$ the space of $(H_1,H_2)$-coherent distributions on $\CH^{(S)}$ with respect to
   $\Hom$-spaces.
\end{defn}

Consider the case $G$ is anisotropic. In particular, there is no proper parabolic subgroup of $G$ so that all the
automorphic representations on $G(\BA)$ are cuspidal and their period integrals are well-defined. 

\begin{defn}[Coherence with respect to period integrals]\label{defn-coherent}
   Assume $G$ is anisotropic. Let $(H_1,H_2)$ be two reductive subgroups of $G$. A distribution $J$ on $\CH^{(S)}$ is
   called {\em $(H_1,H_2)$-coherent} with respect to period integrals if 
   \begin{itemize}
   \item it is separable, say,
   \[J\left( f^{(S)} \right) = \sum_{\pi} g_\pi 
   \tr \pi^{(S)}(f^{(S)}) , \quad f^{(S)} \in \CH^{(S)}\]
   where $\pi$ runs over $S$-equivalent classes of cuspidal automorphic representations on $G(\BA)$.
   \item  For any $\pi$, if $g_\pi \not= 0$, then there exists a cuspidal automorphic representation $\pi'$ on $G(\BA)$
	  which is $S$-equivalent to $\pi$, that is, $\pi^{(S)} \cong \pi^{'(S)}$ such that for some $i=1,2$, the period integral
	  \[ \int_{H_i(F) \bs H_i(\BA)} \varphi(h)dh\]
	  is nonzero for some $\varphi \in \pi'$.
   \end{itemize}
   Denote by $\CH^{(S),*,\coh}$ the space of $(H_1,H_2)$-coherent distributions on $\CH^{(S)}$ with respect to
   period integrals.
\end{defn}

It is clear that $\CH^{(S),*,\coh}$ is contained in $\CH^{(S),*,\coh}_0$. In the following sections, as we shall
focus on the anisotropic case, we shall simply call coherent distributions with respect to period integrals by
coherent.

\subsection{Distributions for archimedean local heights}\label{sec-dist-height}

Let $(G,D_G)$ be a Shimura datum (See \cite[Definition 5.5]{Mil05}). In other words, $G$ is
a reductive group over $\BQ$ and $D_G$ is a $G_\BR$-conjugacy class of homomorphisms
$S_\BR = \Res_{\BC/\BR} \BG_m \ra G_\BR$ satisfying certain conditions. In particular, $D_G$
is a Hermitian symmetric domain. 

The Shimura datum $(G,D_G)$ gives an inverse limit $X$ of 
Shimura varieties $\{X_U = X_{G,U}\}_U$ where $U$ runs over open compact subgroups of $G(\BA_f)$.  
For each neat $U$, $X_U$ is a smooth quasi-project variety over $\BC$
given by \cite[Lemma 5.13]{Mil05}
\[X_U = G(\BQ) \bs D_G \times G(\BA_f)/U 
\cong \bigsqcup_{g} \Gamma_g \bs D_G^+\]
where $D_G^+$ is a connected component of $D_G$ and $g$ runs over a set of representatives for the double coset 
$G(\BQ)^+ \bs G(\BA_f)/U$ with $\Gamma_g = gUg^{-1} \cap G(\BQ)^+$. 
Here, $G(\BQ)^+ = G(\BQ) \cap G(\BR)^+$ with $G(\BR)^+$ the preimage of the identity component of 
$G^\ad(\BR)$ under the quotient map $G(\BR) \ra G^{\ad}(\BR)$.
We shall denote points on $X_U$ by $[z,g]_U$ for the class represented by $(z,g)$ with
$z \in D_G$, $g \in G(\BA_f)$. 

In general, the Shimura variety $X_U$ is not projective. In the following, we shall assume
$G$ is anisotropic so that $X_U$ is projective. 

Denote by $n$ the dimension of $X_U$. If $V \subset U$ be two open compact subgroups of $G(\BA_f)$,
denote by $i_{V,U}: X_V \ra X_U$  the natural projection. Then $i_{V,U}$ is a finite morphism.

Denote by $\CS = \CS(G(\BA_f))$ the space of Schwartz functions on $G(\BA_f)$. For any finite set $S$ of nonarchimedean
places, let $\CS_S = \CS(G(\BA_S))$ and $\CS^{(S)} = \CS\left( G(\BA_f^{(S)}) \right)$. 
For each $U$, denote by $\CS_U = \CS(U \bs G(\BA_f)/U)$ the space of bi-$U$-invariant Schwartz functions on $G(\BA_f)$.
Then, there is the Hecke corresponding $R_U$ of $\CS_U$ on $X_U$ given by
\[R_U(f)[z,x]_U = \sum_{g \in G(\BA_f)/U} f(g)[z,xg]_U\]
for any $[z,x]_U \in X_U$. It also induces actions of $\CS_U$ on the group of cycles $Z^i(X_U)$ for each $i$.

Equip each $X_U$ with the K\"ahler metric induced by the fixed
$G(\BR)$-invariant K\"ahler metric on $D_G$. Its K\"ahler form
$\omega_U$ satisfies $\omega_V=i_{V,U}^*\omega_U$ for $V\subset U$.

Let 
\[\iota: (H,D_H) \lra (G,D_G)\]
be a morphism of Shimura data, that is, a morphism $H \ra G$ sending $D_H$ to $D_G$. 
In the following, we assume the morphism $H \ra G$ is an injection. In particular, for any neat $U$
and $U_H = U \cap H(\BA_f)$, there is a finite morphism
\[\iota_{U}: X_{H,U_H} \lra X_{G,U}.\]

Now consider two such morphisms
\[\iota_i: (H_i,D_{H_i}) \lra (G,D_G), \quad i=1,2.\]
Denote by $n_i = \codim(D_{H_i},D_G)$, $i=1,2$. We require that
\[n+1 = n_1 + n_2.\]

We assume that the images of $D_{H_1}$ and $D_{H_2}$ contain
a common point $o\in D_G$ whose stabilizer
$U_\infty\subset G(\BR)$ is a maximal compact subgroup.
Thus $D_G=G(\BR)/U_\infty$ and
$\iota_i(D_{H_i})=H_i(\BR)\cdot o$ for $i=1,2$.

For each $U$, denote by $U_i = U \cap H_i(\BA_f)$, $i=1,2$ and 
\[Y_{i,U} = \iota_{U,*}[X_{H,U_i}] \in Z^{n_i}(X_U).\]
In the following, we shall consider a distribution  given by the intersection of $Y_{1,U}$ and $Y_{2,U}$.

Let $S$ be a finite set of nonarchimedean places in $\BQ$ containing all the ``ramified places'', that 
is, the places $v$ where $G,H_1,H_2$ are ramified.  

Denote $\CS_S^0$ the subspace of $\CS_S$ such that for any 
$f \in \CS^0 = \CS_S^0 \otimes \CS^{(S)}$, say  $f \in \CS_U$ with certain $U$, 
the two cycles $R_U(f)Y_{1,U}$ and $Y_{2,U}$ are disjoint. This means that for every double coset $UgU$ contained in $\supp(f)$, 
the cycles $R_U(\mathbf{1}_{UgU})Y_{1,U}$ and $Y_{2,U}$ are disjoint. For each $U$, write $\CS^0_U = \CS_U \cap \CS^0$.

\begin{remark}
	In many cases, $\CS^0$ contains enough test functions to separate representations. For
	example, in the AGGP case,  $\CS^0$ contains all the regular supported functions which 
	can separate the tempered spectrum (Lemma \ref{lem-disjoint}, \cite[Theorem  3.9]{Zha12} and \cite[Appendix A.2]{Zha14}).
\end{remark}

For $f\in\CS_U^0$, define
\[
  \langle R_U(f)Y_{1,U},Y_{2,U}\rangle_{g_U}
  =
  \Vol(U_1)\Vol(U_2)
  \int_{R_U(f)Y_{1,U}\times Y_{2,U}} g_U,
\]
where $U_i=U\cap H_i(\BA_f)$ and the Haar measure on each
$H_i(\BA_f)$ is fixed independently of $U$.

Let $g=(g_U)_U$ be a family of harmonic Green currents for the
diagonals $\Delta X_U\subset X_U^2$. We assume that for every
inclusion $V\subset U$ of neat levels, with $p=i_{V,U}$, we have
\begin{equation}
\label{trace-comp}
    (p\times\mathrm{id})_*g_V
    =(\mathrm{id}\times p)^*g_U
    \qquad\text{on }X_U\times X_V.
\end{equation}
The Green currents of Theorem \ref{thm-main-global} satisfy this
identity. 

\begin{lem}
   Let $f \in \CS^0$ be bi-$U$-invariant. Then for any $V \subset U$, we have
   \[\langle R_U(f)Y_{1,U}, Y_{2,U} \rangle_{g_U}  = \langle R_V(f)Y_{1,V}, Y_{2,V} \rangle_{g_V}.\] 
   In particular, we have a linear functional or a distribution 
\[\langle R(f)Y_1,Y_2 \rangle_g, \quad f \in \CS^0.\]
\end{lem}
\begin{proof}
Put $p=i_{V,U}$, $V_i=V\cap H_i(\BA_f)$, and
$d_i=[U_i:V_i]$. The covering
$X_{H_i,V_i}\to X_{H_i,U_i}$ has degree $d_i$. Hence
\[
    p_*Y_{i,V}=d_iY_{i,U},\qquad i=1,2.
\]
Since $f$ is bi-$U$-invariant, decomposing each right $U$-coset
into right $V$-cosets gives
\[
    R_V(f)=p^*R_U(f)p_*
\]
on cycles. In particular, if $Z=R_U(f)Y_{1,U}$, then
$R_V(f)Y_{1,V}=d_1p^*Z$.

By the condition (\ref{trace-comp}) and the
projection formula,
\[
\begin{aligned}
 \int_{p^*Z\times Y_{2,V}}g_V
 &=\int_{Z\times Y_{2,V}}(p\times\mathrm{id})_*g_V\\
 &=\int_{Z\times Y_{2,V}}(\mathrm{id}\times p)^*g_U\\
 &=d_2\int_{Z\times Y_{2,U}}g_U.
\end{aligned}
\]
The disjointness assumption ensures that these integrals are
taken away from the singularities of the kernels. The integral
at level $V$ is therefore $d_1d_2$ times the integral at level
$U$. Multiplying by $\Vol(V_1)\Vol(V_2)$ and using
$d_i\Vol(V_i)=\Vol(U_i)$ proves the assertion.
\end{proof}

Denote by $\CS^{0,*}$ the space of distributions on $\CS^0$. For a distribution $J \in \CS^{0,*}$, 
$J$ is called $(H_1,H_2)$-coherent (or coherent) if for any $f_S \in \CS_S^0$, the  distribution
\[J\left( f_S \otimes f^{(S)} \right), \quad f^{(S)} \in \CH^{(S)}\]
on the spherical Hecke algebra $\CH^{(S)}$ for $G(\BA^{(S)})$ is $(H_1,H_2)$-coherent (Section \ref{sec-coherent}).
Denote by $\CS^{0,*,\coh}$ the space of coherent distributions on $\CS^0$. In particular, for a fixed $f_S \in \CS_S^0$,
there is a restriction map
\[\CS^{0,*}/\CS^{0,*,\coh} \lra \CH^{(S),*}/\CH^{(S),*,\coh}, \quad J \mapsto J(f_S \otimes \cdot).\]

\begin{lem}
Let $g_1$ and $g_2$ be two families of harmonic Green currents
satisfying the condition (\ref{trace-comp}). Then
\[
    \langle R(\cdot)Y_1,Y_2\rangle_{g_1}
    =
    \langle R(\cdot)Y_1,Y_2\rangle_{g_2}
    \quad\text{in }\CS^{0,*}/\CS^{0,*,\coh}.
\]
\end{lem}
\begin{proof}
Fix $f_S\in\CS_S^0$ and choose a neat level $U=U_SU^{(S)}$
at which to compute the pairing. Put $D_U=g_{1,U}-g_{2,U}$
and let $\eta_U$ be its harmonic projection on $X_U^2$.
Since $\partial\bar\partial D_U=0$, the pairing of $D_U$ with
$R_U(f)Y_{1,U}\times Y_{2,U}$ equals that of $\eta_U$.
Indeed, for $t>0$, the $\partial\bar\partial$-lemma gives
\[
    e^{-t\Delta_{X_U^2}}D_U-\eta_U
    \in\operatorname{im}\partial+\operatorname{im}\bar\partial.
\]
Its integral over the product cycle vanishes by Stokes' theorem.
As $t\ra0$, heat regularization converges smoothly on the support
of the cycle, which is disjoint from the diagonal.

Put $d_i=n-n_i$. By the K\"unneth decomposition, the component
of $\eta_U$ contributing to the pairing is a finite sum of
$\pr_1^*\alpha\wedge\pr_2^*\beta$, with $\alpha$ and $\beta$
harmonic of types $(d_1,d_1)$ and $(d_2,d_2)$, respectively.
Decomposing the first factor further, we may assume that
$\alpha$ belongs to an automorphic realization $\pi$.
For $f=f_S\otimes f^{(S)}$, the contribution of this term is,
up to the fixed volume factors,
\[
    \left(\int_{R_U(f)Y_{1,U}}\alpha\right)
    \left(\int_{Y_{2,U}}\beta\right).
\]
As a function of $f^{(S)}$, it is a multiple of
$\tr\pi^{(S)}(f^{(S)})$. If the coefficient is nonzero, the
integral of the Hecke translate of $\alpha$ over $Y_{1,U}$ is
nonzero. Hence the $H_1$-period is nonzero on $\pi$.
By Definition~\ref{defn-coherent}, the resulting finite sum
is coherent.
\end{proof}

\begin{defn}
   Denote by
   \[H = \langle R(\cdot) Y_1,Y_2 \rangle_g \in \CS^{0,*}/\CS^{0,*,\coh}\]
   where $g = (g_U)_U$ is any harmonic Green current on $X^2$ for $X$ satisfying the condition
   (\ref{trace-comp}).
\end{defn}

We expect that there is a geometric expansion of $H$ into orbital integrals.
To simplify our situation,  we moreover assume that in the definition of $\CS_S^0$, there is a place $v_1 \in S$ 
such that  $f_{v_1} \in \CS_S^0$ is supported on  the relative elliptic semisimple locus. Here, $x \in G(\BQ_{v_1})$ 
is called {\em semisimple} if the orbit $H_1xH_2$ is closed and {\em elliptic} if the center of the stabilizer  $(H_1 \times H_2)_x$ is
anisotropic.

\begin{thm}\label{thm-RTF-geo}
   There exists a smooth function $m$ on $(G(\BR)- U_\infty)$, with $U_\infty$ a maximal compact subgroup of $G(\BR)$, 
	which has compact support on $G(\BR)$ such that 
   \[H = \sum_{\gamma \in H_1(\BQ) \bs G(\BQ)/H_2(\BQ)} 
   \CO\left( \gamma, m \otimes \cdot \right) \in \CS^{0,*}/\CS^{0,*,\coh}.\]
   Here, for $f \in \CS^0$ and an elliptic element $\gamma \in G(\BQ)$, 
		   \[\CO\left( \gamma, m \otimes f \right) = 
		    \Vol([(H_1 \times H_2)_\gamma]) \int_{(H_1 \times H_{2})_\gamma(\BA) \bs (H_1 \times H_2)(\BA)} 
		    (m \otimes f)\left(h_1^{-1}\gamma h_2\right)dh_1dh_2.\]
\end{thm}

Before we give the proof of Theorem \ref{thm-RTF-geo}, we prove that the
orbital integrals in the theorem are well-defined.

\begin{lem}\label{orbi-well-defined}
Let $f \in \CS^0$. Then for any elliptic element $\gamma \in G(\BQ)$, the orbital integral
$\CO\left( \gamma, m \otimes f \right)$ is well-defined.  Moreover, the sum
 \[\sum_{\gamma \in H_1(\BQ) \bs G(\BQ) / H_2(\BQ)} \CO\left( \gamma, m \otimes f \right)\]
is in fact a finite sum. 
\end{lem}
\begin{proof}
Choose compact subsets $C_i\subset H_i(\BA)$ mapping onto
$H_i(\BQ)\bs H_i(\BA)$, and let $C_\infty\subset G(\BR)$
be a compact set containing the closure of the support of $m$.
For $h_i\in C_i$, a term indexed by $\gamma\in G(\BQ)$ can
contribute only if
\[
  \gamma\in G(\BQ)\cap
  C_1\bigl(C_\infty\times\supp(f)\bigr)C_2^{-1}.
\]
This set is finite since $G(\BQ)$ is discrete and closed in $G(\BA)$.

For each such $\gamma$, consider the compact subset of
$C_1\times C_2$ on which
$h_{1,f}^{-1}\gamma h_{2,f}\in\supp(f)$.
By the disjointness condition on $\supp(f)$, its image under
\[
  (h_1,h_2)\longmapsto h_{1,\infty}^{-1}\gamma h_{2,\infty}
\]
is disjoint from $U_\infty$. Hence $m$ is bounded on this image.
The sum of the absolute values of the contributing terms is
therefore integrable over $[H_1]\times[H_2]$.
Grouping by rational double cosets and unfolding gives the stated
orbital integrals, each absolutely convergent. Only finitely many
double cosets contribute.
\end{proof}

\subsection{The proof of Theorem \ref{thm-RTF-geo}  }

Let $X$ be the Shimura variety associated to a Shimura datum $(G,D_G)$. We assume the reductive group $G$ is anisotropic.
Let $U$ be a neat open compact subgroup of $G(\BA_f)$ and $X_U$ is the Shimura variety with level $U$. 

Denote by $1_U \in \CS_U$ the characteristic function of $U$. Consider the Poincare series
\[G_s(x,y) = \sum_{\gamma \in G(\BQ)} (m_s \otimes 1_U)(x^{-1} \gamma y) \in D^{n-1,n-1}(X_U^2)\]
where $m_s \in A^{n-1,n-1}\left( (G(\BR) - U_\infty)/U_\infty, \wedge^{n-1,n-1} (\fp_\BC^*)^2 \right)$ is the spherical function
considered in the local theory (Theorem \ref{thm-main-local}). By Theorem \ref{thm-main-global}, applied to each connected
component of $X_U$, the current $G_s$ admits a meromorphic
continuation with a simple pole at $s=\rho_0$. Put
\[
  G=-i\lim_{s\to\rho_0}
  \left(G_s-
  \frac{2\rho_0\Res_{s=\rho_0}G_s}{s^2-\rho_0^2}\right).
\]
Then $G$ is a harmonic Green current for $\Delta X_U$.

Let $Y_{1,U}$ and $Y_{2,U}$ be two subvarieties of $X_U$ associated to two subgroups $H_1$ and $H_2$ of $G$. Denote by
 $n_1$ and $n_2$ their codimensions. Consider the distribution
 \[H = \langle R_U(\cdot)Y_{1,U},Y_{2,U} \rangle_G \in \CS^{0,*}_U/\CS^{0,*,\coh}_U.\]
Here, $\CS^{0,*}_U$ is space of distributions on $\CS^0_U$ and $\CS^{0,*,\coh}_U$ is the subspace of coherent distributions.
We shall prove that there exists a smooth function $m$ on $(G(\BR)- U_\infty)$ with compact support on $G(\BR)$ such that 
   \[H = \sum_{\gamma \in H_1(\BQ) \bs G(\BQ)/H_2(\BQ)} 
   \CO\left( \gamma, m \otimes \cdot \right) \in \CS^{0,*}_U/\CS^{0,*,\coh}_U.\]
As $U$ can be arbitrary small, this proves Theorem \ref{thm-RTF-geo}.

Fix $s_2>|\rho_0|$ sufficiently large and an integer $j\geq n$.
Put $a=s_2^2-\rho_0^2$. Choose a smooth bi-$U_\infty$-invariant
function $\chi$ on $G(\BR)$ with compact support which is equal
to one near $U_\infty$. Put
\[
  m_0=-i\chi\,\delta_{\rho_0,j}m_{s_2},
  \qquad
  m_\infty=-i(1-\chi)\,\delta_{\rho_0,j}m_{s_2},
\]
where $\delta_{\rho_0,j}$ acts on $m_s$ in the variable $s$
and is evaluated at $s=s_2$. For $?=0,\infty$, write
\[
  G_?(x,y)=\sum_{\gamma\in G(\BQ)}
  (m_?\otimes 1_U)(x^{-1}\gamma y).
\]
Thus $G_0+G_\infty=-i\delta_{\rho_0,j}G_{s_2}$.

For an open compact subgroup $U$ of $G(\BA_f)$ and $(p,q)$, denote by $\CU = U_\infty \cdot U$ and $C^\infty(G(\BA)/\CU,\tau^{p,q})$ 
the space of vector-valued (smooth) automorphic forms
\[\varphi: G(\BQ) \bs G(\BA)/U \lra \tau^{p,q}\]
such that
\begin{equation}\label{equ-right-K}
	\varphi(gk) = \tau^{p,q}(k)^{-1}\varphi(g), \quad g \in G(\BA), k \in U_\infty.
\end{equation}
Then we may identify $C^\infty(G(\BA)/\CU,\tau^{p,q})$  with $A^{p,q}(X_U)$.
(See Section \ref{sec-automorpic} for the definition of $\tau^{p,q}$).

For any automorphic representation $\pi$ of $G(\BA)$, we shall view any vector 
$\varphi \in (\pi \otimes \tau^{p,q})^{\CU}$ as an element in $C^\infty(G(\BA)/\CU,\tau^{p,q})$.

\begin{prop}\label{prop-green-diff}
We have
\[
  G=G_0+G_\infty+G_{\mathrm{diff}},
\]
where $G_{\mathrm{diff}}$ is a continuous form on $X_U^2$.
More precisely, put
\[
  c_j(\lambda)=
  \begin{cases}
    \displaystyle\frac{a^j}{\lambda(a+\lambda)^j},
        & \lambda>0,\\[6pt]
    \displaystyle-\frac{j}{a}, & \lambda=0.
  \end{cases}
\]
Then
\[
  G_{\mathrm{diff}}^{(p-1,q-1)}(x,y)
  =-2i(-1)^{p+q}
    \sum_{\varphi} c_j(\lambda(\varphi))
    (\Lambda\varphi)(x)\otimes(*\overline{\varphi})(y),
\]
where $\varphi$ runs over an orthonormal basis of Laplacian
eigenforms of type $(p,q)$ on $X_U$.
\end{prop}

\begin{proof}
Put $z=s^2-\rho_0^2$. On the $\lambda$-eigenspace,
$\delta_{\rho_0,j}$ replaces $(z+\lambda)^{-1}$ by its
Taylor polynomial of degree $j-1$ at $z=a$, evaluated at $z=0$.
For $\lambda>0$, the remainder is
\[
  \frac{1}{\lambda}
  -\sum_{k=0}^{j-1}\frac{a^k}{(a+\lambda)^{k+1}}
  =\frac{a^j}{\lambda(a+\lambda)^j}.
\]
For $\lambda=0$, the pole subtraction in the definition of $G$
removes the entire term $1/z$, whereas the Taylor polynomial
has value $j/a$ at $z=0$. The asserted formula now follows
from \eqref{equ-intro-spec} and
$G_0+G_\infty=-i\delta_{\rho_0,j}G_{s_2}$.
The positive-eigenvalue sum converges absolutely and uniformly
by Theorem~\ref{meromorphic estimate}, and the zero-eigenvalue
sum is finite.
\end{proof}

For $?=0,\infty,\mathrm{diff}$ and $f\in\CS_U^0$, put
\[
  H_?(f)=\Vol(U_1)\Vol(U_2)
  \int_{R_U(f)Y_{1,U}\times Y_{2,U}}G_?.
\]

For any $f \in \CS_U$, denote by
\[G_{f,\infty}(x,y) = \sum_{\gamma \in G(\BQ)} \left( m_\infty \otimes f \right)\left( x^{-1} \gamma y \right) \in A^{n-1,n-1}(X_U^2).\]

\begin{prop}\label{thm-Poincare-infty}
For $f\in\CS_U$ and $\varphi\in A^{p,q}(X_U)$, put
\[
  \bigl(R(m_\infty\otimes f)\varphi\bigr)(x)
  =
  \int_{X_U}
  G_{f,\infty}^{(p-1,q-1)}(x,y)\wedge\varphi(y).
\]
Then
\[
  G_{f,\infty}^{(p-1,q-1)}(x,y)
  =
  (-1)^{p+q}
  \sum_\pi\sum_\varphi
  \bigl(R(m_\infty\otimes f)\varphi\bigr)(x)
  \otimes(*\overline{\varphi})(y),
\]
where $\pi$ runs over the automorphic spectrum with multiplicity
and $\varphi$ runs over an orthonormal basis of
$(\pi\otimes\tau^{p,q})^\CU$ consisting of Laplacian eigenforms.
The series converges in $C^\infty(X_U^2)$.
\end{prop}

\begin{proof}
We first justify the unfolding of the integral defining
$R(m_\infty\otimes f)$ and the smoothness of its kernel.
Since $f$ has compact support and $X_U$ is compact,
absolute convergence of the unfolded integral follows from
\begin{equation}\label{abs-conv-m-infty}
  \int_{G(\BR)} \|m_\infty(g)\|\,dg < \infty.
\end{equation}
By the Cartan integration formula, up to a positive constant,
\[
  \int_{G(\BR)} F(g)\,dg
  =
  \int_{U_\infty}\int_{\fa_+}\int_{U_\infty}
  F\bigl(k_1\exp(u)k_2\bigr)
  J(u)\,dk_1\,du\,dk_2,
  \qquad F\in C_c^\infty(G(\BR)),
\]
where
\[
  J(u)=\prod_{\alpha\in\Sigma^+}
  \sinh^{m_\alpha}\!\bigl(\alpha(u)\bigr).
\]
Here $\Sigma^+$ is the set of positive restricted roots and
$m_\alpha$ is the dimension of the root space $\fg_\alpha$.
Put $\rho=\frac12\sum_{\alpha\in\Sigma^+}m_\alpha\alpha$.
There is a constant $C>0$ such that
\[
  |J(u)|
  \leq C
  \prod_{\alpha\in\Sigma^+}
  \left(\frac{\alpha(u)}{1+\alpha(u)}\right)^{m_\alpha}
  e^{2\rho(u)}.
\]

Fix $0<B<1$ and recall that $a=s_2^2-\rho_0^2$.
On a sufficiently small circle about $s_2$, we have
$\Re(s^2-\rho_0^2)\geq a/2$.
The long-distance estimate in Theorem~\ref{thm-main-local}
and Cauchy's formula, applied to the finitely many parameter
derivatives in $\delta_{\rho_0,j}$, give
\[
  \|m_\infty(\exp u)\|
  \ll_{s_2,j,B}
  \exp\bigl(-B\sqrt{a/2}\,\|u\|\bigr)
  \qquad (\|u\|\geq 1).
\]
Choose $s_2$ sufficiently large that
$B\sqrt{a/2}>2\|\rho\|$.
Since $2\rho(u)\leq 2\|\rho\|\|u\|$ and $m_\infty$ vanishes
near $U_\infty$, the Cartan integration formula gives
\eqref{abs-conv-m-infty}.

The same decay holds for each fixed covariant derivative.
Indeed, away from the diagonal, $m_s$ satisfies the eigenvalue
equation in both variables. Interior elliptic estimates for
$\Delta_x+\Delta_y$ on balls of fixed radius are uniform along
the symmetric space and for $s$ on the above circle.
Applying these estimates before Cauchy's formula gives the
assertion outside the compact region where $\chi$ varies.
Taking $s_2$ sufficiently large, the orbit count in the proof
of Proposition~\ref{Laplace main2} now gives locally uniform
convergence of the Poincar\'e series for $G_{f,\infty}$ with
all derivatives. Thus $G_{f,\infty}$ is smooth. Unfolding its
kernel integral gives right convolution, which preserves each
automorphic summand.

We now compute the Fourier coefficients. Let $\varphi_1$ run
over an orthonormal basis of Laplacian eigenforms of type
$(p-1,q-1)$ on $X_U$. For the second variable, take the
orthonormal basis
\[
  \varphi_2=(-1)^{p+q}*\overline{\varphi},
\]
where $\varphi$ runs over the basis of $(p,q)$-forms in the
statement. Since $X_U$ is compact and the kernel is smooth,
its double Fourier expansion
\[
  G_{f,\infty}^{(p-1,q-1)}
  =
  \sum_{\varphi_1,\varphi_2}
  \left\langle G_{f,\infty}^{(p-1,q-1)},
               \varphi_1\otimes\varphi_2\right\rangle
  \varphi_1\otimes\varphi_2
\]
converges in $C^\infty(X_U^2)$. By the form-kernel convention
of Remark~\ref{two way}, we have
\[
  \left\langle G_{f,\infty}^{(p-1,q-1)},
               \varphi_1\otimes\varphi_2\right\rangle
  =
  \left\langle R(m_\infty\otimes f)\varphi,\varphi_1\right\rangle.
\]
Summing first over $\varphi_1$ and substituting
$\varphi_2=(-1)^{p+q}*\overline{\varphi}$ gives the asserted
expansion.
\end{proof}

The reductive Lie group $G(\BR)$ involves the $4$-tuple $(G(\BR),U_\infty,\sigma, \kappa)$ (see Section \ref{sec-automorpic}). 
The complex structure on $G(\BR)/U_\infty$ is given by the adjoint action of an element $J \in Z(U_\infty)$ on $\fp$. The Kahler 
metric on $G(\BR)/U_\infty$ is induced by the restriction of the bilinear form $\kappa$ on $\fp$ with the associated 2-form
$\omega$. 

Write $H = H_i$ with $i=1,2$. We require that the 4-tuple $(H(\BR),U_{\infty,H},\sigma_H,\kappa_H)$ on the reductive Lie group $H(\BR)$ is 
restricted from that of $G(\BR)$ in the sense
that
\begin{itemize}
	\item $U_{\infty,H} = U_\infty \cap H(\BR)$.
	\item $\sigma$ preserves $\fh$ and $\sigma_H = \sigma|_\fh$ so that we have the Cartan decomposition
		\[\fh = (\fh \cap \fk) \oplus (\fh \cap \fp).\]
	\item $\kappa_H = \kappa|_\fh$. 
\end{itemize}

The complex structure on $H(\BR)/U_{\infty,H}$ is given by the adjoint action of an element $J_H \in Z(U_{\infty,H})$ on $\fp \cap \fh$.
We require that such action on $\fp \cap \fh$ is compatible with the one on $\fp$ by the above $J$. In particular, the embedding
\[H(\BR)/U_{\infty,H} \hookrightarrow G(\BR)/U_\infty\]
is a holomorphic map of Kahler manifolds.
Similarly, the Kahler  metric on $H(\BR)/U_{\infty,H}$ is induced by the restriction of the bilinear form $\kappa_H$ on $\fp \cap \fh$ 
with the associated 2-form $\omega_H$. 


Put $d_i=n-n_i$ and
\[
  \Vol_{H_i}=\frac{\omega_{H_i}^{d_i}}{d_i!},
  \qquad i=1,2.
\]

Give $U_{\infty,H_i}$ its Haar probability measure and choose
Haar measure on $H_i(\BR)$ so that the quotient measure on
$H_i(\BR)/U_{\infty,H_i}$ is the K\"ahler volume measure.

\begin{lem}\label{lem-coh-inf-diff}
	The distributions $H_\infty$ and $H_\mathrm{diff}$ both belong to $\CS_U^{0,*,\coh}$.
\end{lem}
\begin{proof}
Fix $f_S\in\CS_S^0$ and choose a neat product level
$U=U_SU^{(S)}$, with $U^{(S)}$ hyperspecial outside $S$,
at which to compute the pairing. Write
$f=f_S\otimes f^{(S)}$, with $f^{(S)}\in\CH^{(S)}$.

For $H_\infty$, moving the Hecke correspondence to the first
variable of the kernel gives
\[
  H_\infty(f)=\Vol(U_1)\Vol(U_2)
  \int_{Y_{1,U}\times Y_{2,U}}G_{f,\infty}.
\]
Indeed, for $t\in G(\BA_f)$ one has
\[
  \sum_{g\in G(\BA_f)/U} f(g)\,1_U(g^{-1}t)=f(t).
\]
Apply Proposition~\ref{thm-Poincare-infty} with $p=q=n_2$.
The two factors to be integrated are
$R(m_\infty\otimes f)\varphi$ and $*\overline{\varphi}$.

For $H_{\mathrm{diff}}$, Proposition~\ref{prop-green-diff} gives
\[
\begin{aligned}
  H_{\mathrm{diff}}(f)
  ={}&-2i\,\Vol(U_1)\Vol(U_2)
  \sum_\varphi c_j(\lambda(\varphi))\\
  &\quad\times
  \left(\int_{R_U(f)Y_{1,U}}\Lambda\varphi\right)
  \left(\int_{Y_{2,U}}*\overline{\varphi}\right),
\end{aligned}
\]
where $\varphi$ runs over an automorphic orthonormal eigenbasis
of type $(n_2,n_2)$, including the harmonic forms.

In both expansions, the dependence of a summand belonging to
$\pi$ on $f^{(S)}$ is through
$\tr\pi^{(S)}(f^{(S)})$, since the spherical line outside $S$
is one-dimensional. To check absolute summability of the
coefficients, take $f^{(S)}$ to be the unit of $\CH^{(S)}$.
For $H_\infty$, the smooth kernel has rapidly decreasing spectral
coefficients, so its expansion can be integrated absolutely over
the two compact cycles. For $H_{\mathrm{diff}}$, the same
conclusion follows from the absolute uniform convergence in
Proposition~\ref{prop-green-diff}. We may thus group the terms
by their spherical Hecke characters.

A nonzero coefficient requires a nonzero integral over $Y_{1,U}$
of a vector in the corresponding automorphic realization, after
applying the Hecke operator at $S$. Hence the $H_1$-period is
nonzero on that realization. The assertion follows from
Definition~\ref{defn-coherent}.
\end{proof}

In particular, 
\[H = H_0 \in \CS^{0,*}_U/\CS^{0,*,\coh}_U.\]

\begin{defn}
Denote by
\[m = \left( m_0^{(n_2-1,n_2-1)} \Big| \Vol_{H_1} \otimes \Vol_{H_2} \right).\]
Then $m$ is smooth on $G(\BR)-U_\infty$ with compact support on $G(\BR)$.
\end{defn}

The following lemma finishes the proof of Theorem \ref{thm-RTF-geo}.

\begin{lem}
   We have the geometric expansion
   \[H_0(f) = \sum_{\gamma \in H_1(\BQ) \bs G(\BQ)/H_2(\BQ)} 
   \CO\left( \gamma, m \otimes f \right) \quad f \in \CS^0_U.\]
\end{lem}
\begin{proof}
	As before in the proof of Lemma \ref{lem-coh-inf-diff}, we have
	\[H_0(f) = \int_{[H_1 \times H_2]} \left( G_{f,0}^{(n_2-1,n_2-1)}(h_1,h_2) \Big| \Vol_{H_1} \otimes \Vol_{H_2}\right)
	dh_1dh_2, \quad f \in \CS_U^0.\]
	Here,
	\[G_{f,0}(x,y) = \sum_{\gamma \in G(\BQ)} (m_0 \otimes f)(x^{-1} \gamma y)\]
	so that
	\[\left( G_{f,0}^{(n_2-1,n_2-1)}(h_1,h_2) \Big| \Vol_{H_1} \otimes \Vol_{H_2}\right) = 
	\sum_{\gamma \in G(\BQ)} (m \otimes f)\left(h_1^{-1} \gamma h_2\right).\]
	The above geometric expansion now is clear. The expansion is well-defined by Lemma \ref{orbi-well-defined}.
\end{proof}

The choices of $s_2$, $j$, and $\chi$, and hence the function
$m$, are independent of $U$. For each fixed $f_S\in\CS_S^0$,
Lemma \ref{lem-coh-inf-diff} shows that the difference between
$H$ and the orbital sum is coherent as a distribution in
$f^{(S)}\in\CH^{(S)}$. This proves Theorem \ref{thm-RTF-geo}.

\subsection{The AGGP case}\label{sec-semi-global}

In this section, applying Theorem \ref{thm-RTF-geo}, we reduce the archimedean arithmetic smooth matching for the AGGP conjecture to 
a local comparison.

Let $F$ be a totally real field. Let $E$ be a quadratic totally imaginary field extension of $F$. 
Let $W$ be a Hermitian space with respect to $E/F$. Assume that there is a unique archimedean place $v_0$ of $F$ such that
the signature of $W_{v_0}$  is $(n-1,1)$ while the signature of $W$ at all the other archimedean places is $(n,0)$.
Let $V = W \oplus Eu$ with $u$ of norm one. Denote by $G = \RU(V) \times \RU(W)$ and $H = \RU(W)$. We view $H$  as a subgroup of $G$
by the diagonal embedding. Denote by $X$ the Shimura variety associated to $G$ and $Y$ the Shimura variety associated to $H$ (See \cite[Section 27]{GGP} for
their Shimura data).
The dimension of $X$ is $2n-1$ and the codimension of $Y$ in $X$ is $n$. 

In the following, we assume $F \not= \BQ$. In particular,  $G$ is anisotropic and for each open compact subgroup $U$ of $G(\BA_f)$, 
$X_U$ is projective.  

Consider the distribution
\[H_{v_0} = \langle R(\cdot)Y,Y \rangle_g \in \CS^{0,*}/\CS^{0,*,\mathrm{coh}}.\]
Here, $g = (g_U)_U$ is any harmonic Green current for $\Delta X$ satisfying (\ref{trace-comp}). Note that in the definition, we have fixed a nonarchimedean
place $v_1$ such that for any $f = \otimes_v f_v \in \CS^0$, $f_{v_1}$ is supported on the elliptic semisimple locus (with respect
to the left and right action of $H$ on $G$).

For the analytic side, denote by $G' = \GL_{n,E} \times \GL_{n+1,E}$ with the two subgroups
$H_1' = \GL_{n,E}$ and $H_2' = \GL_n \times \GL_{n+1}$. Here, we embed $\GL_{n,E}$ into $\GL_{n+1,E}$ by $g \mapsto \matrixx{g}{}{}{1}$
and then embed $H_1'$ into $G'$ diagonally. Denote by $Z'$ the center of $G'$ and $Z_{H_2'}$ the center of $H_2'$.

Denote by $\CS' = \CS(G'(\BA))$. Fix a nonarchimedean place $v_1'$ distinct to $v_1$. 
Denote by $\CS^{'0}$ the subspace of $\CS'$ spanned by functions $f' = \otimes_v f'_v$ 
where $f'_{v_1'}$ is supported on the relative elliptic semisimple locus (with respect to the $(H_1',H_2')$-action on $G'$).

Consider the following distribution on $\CS^{'0}$
\begin{equation}\label{equ-I}
I(s,f') = \int_{[H_1']} \int_{[Z_{H_2'} \bs H_2']} K_{f'}(h_1,h_2) |h_1|^s \eta(h_2)dh_1dh_2,
\quad f' \in \CS^{'0}.
\end{equation}
Here,  if $h_2 = (h_{2,n},h_{2,n+1}) \in H_2'(\BA)$, then $\eta(h_2) = \eta(h_{2,n})^{n+1}\eta(h_{2,n+1})^n$ with
$\eta$ the quadratic character associated to $E/F$. The automorphic kernel function is given by
\[K_{f'}(x,y) = \int_{[Z']} \sum_{\gamma \in G'(F)} f'(x^{-1} z \gamma y) dz.\]
Note that the integral in (\ref{equ-I}) is absolutely convergent as we require
that $f' \in \CS^{'0}$.

We shall compare $H_{v_0}$ with a distribution $I'_{v_0}$
defined below in terms of orbital integrals on $S_{n+1}$.

We consider the matching of orbital integrals. Let $F$ be a field and $E$ be a separable \etale quadratic extension of $F$. 

Denote by $W$  a Hermitian space over $E$ of dimension $n$. Denote by $V = W \oplus Eu$ with
$(u,u) = 1$. Denote by $G_W = \RU(W) \times \RU(V)$. Then $\RU(W)$ embeds into $\RU(V)$ as the stabilizer of $u$. We identify 
\[\RU(W)(F) \bs G_W(F) \stackrel{\sim}{\lra} \RU(V)(F), \quad (g_W,g_V) \mapsto g_W^{-1}g_V\]
so that  $\RU(W)(F)^2$-orbits in $G_W(F)$ equal the $\RU(W)(F)$-conjugacy classes of $\RU(V)(F)$.

On the general linear groups side, we identify $\GL_n(E) \bs (\GL_n(E) \times \GL_{n+1}(E))$ with $\GL_{n+1}(E)$ so that
the $\GL_n(E) \times (\GL_n(F) \times \GL_{n+1}(F))$-orbits in $\GL_n(E) \times \GL_{n+1}(E)$ equal the 
$\GL_n(F) \times \GL_{n+1}(F)$-orbits in $\GL_{n+1}(E)$. Denote by $S_{n+1}$ the variety of $g \in \GL_{n+1,E}$
such that $g\bar{g} = 1$. By Hilbert 90, $S_{n+1}$ is the symmetric space $\GL_{n+1,E}/ \GL_{n+1}$. In particular,
the orbits equal the $\GL_n(F)$-conjugacy classes of $S_{n+1}(F)$. 

Consider the conjugate action of $\GL_{n}$ on $\GL_{n+1}$. We have the quotient map
\[\inv: \GL_{n+1} \lra Q = \BA^{2n+1}, \quad \matrixx{A}{u}{v}{d} \mapsto (\lambda_A,  \{v A^i u\}_{0 \leq i \leq n-1},  d)\]
with $\lambda_A$ (the coefficients of) the characteristic polynomial of $A$.

The following are equivalent (See \cite[Lemma 2.1]{Zha12}):
\begin{itemize}
    \item A matrix $\matrixx{A}{u}{v}{d} \in \GL_{n+1}(F)$ is
    regular semisimple (under the conjugacy action of $\GL_n(F)$).
    \item The vectors $\{A^i u\}$, $i=0,\ldots,n-1$ and $\{vA^j\}$, $j=0,\ldots,n-1$ are both linear independent.
    \item The discriminant
\[\Delta = \det\left(vA^{i+j}u\right)_{0 \leq i,j \leq n-1}\]
is nonzero.
\end{itemize}

 We shall simply call regular for regular semisimple in the following.
 The above quotient map gives a complete invariants for regular orbits. Note that in this case, regular is equivalent to elliptic semisimple.

In the following, we shall denote the conjugacy action by $\bs\bs$.

An element in $S_{n+1}(F)$ is regular if it is
regular as an element of $\GL_{n+1}(E)$ (under the conjagate action of $\GL_{n}(E)$). Then 
\[\GL_n(F) \bs\bs S_{n+1}(F)^\reg \hookrightarrow \GL_{n}(E) \bs\bs \GL_{n+1}(E)^\reg.\]

Fix a basis of $W$ so that we have an embedding
$\RU(V) \hookrightarrow \GL_{n+1,E}$. An element in $\RU(V)(F)$ is regular if it is regular as an
element of $\GL_{n+1}(E)$. Then
\[\RU(W)(F) \bs\bs \RU(V)(F)^\reg \hookrightarrow \GL_{n}(E) \bs\bs \GL_{n+1}(E)^\reg.\]

Note that in this two cases, regular elements must be elliptic.

An regular orbit of $S_{n+1}(F)$ and an regular orbit of $\RU(V)(F)$ are called matching if they have the same
image in $\GL_{n}(E) \bs\bs \GL_{n+1}(E)^\reg$. We then have a bijection via matching orbits
\[\GL_{n}(F) \bs\bs S_{n+1}(F)^\reg \stackrel{\sim}{\lra} \bigsqcup_{V = W \oplus Eu} \RU(W)(F) \bs\bs \RU(V)(F)^\reg.\]
Two regular orbits are matching to each other if and only if they have the
same invariants. The notion of matching is independent on the choice of
the basis of $W$.

A regular orbit $\gamma \in \GL_{n}(F) \bs\bs S_{n+1}(F)^\reg$ is called {\em of type $W$} if it matches with a regular orbit in 
$\RU(W)(F) \bs\bs \RU(V)(F)^\reg$. For the archimedean case $F = \BR$ and $E = \BC$, we also call $\gamma$ is {\em of type $(p,q)$}
if $W$ has signature $(p,q)$. A regular invariant $x \in Q(F)$ is
also called {\em of type $W$} or {\em of type $(p,q)$} if the associated regular
orbit is. 

Let $F$ be a local field. Let $\phi' \in \CS(S_{n+1}(F))$ and $(\phi^W)_W$ with $\phi^W \in \CS(\RU(V)(F))$, $V = W \oplus Eu$. We call
$\phi'$ matches with $(\phi^W)_W$ if for any matching regular orbits $\gamma \in S(F)^\reg$ and $\delta \in \RU(V)(F)^\reg$,
\[\Omega(\gamma)\CO(\gamma,\phi') = \CO(\delta,\phi^W).\]
Here, the two orbital integrals
\[\CO(\gamma,\phi') = \int_{\GL_n(F)} \phi'(\gamma \circ h)\eta(h)dh, \quad \CO(\delta,\phi^W) = \int_{\RU(W)(F)} \phi^W\left( \delta \circ h \right)dh.\]
The transfer factor $\Omega$ is a smooth function on $S(F)^\reg$ satisfying 
\[\Omega(\gamma\circ h) = \eta(h)\Omega(\gamma), \quad \gamma \in S(F)^\reg, h \in \GL_n(F)\]
and in the global setting $\prod_v \Omega_v(\gamma) = 1$ for a rational $\gamma$.

Moreover, for a fixed $W$, if $\phi'$ matches with
$(\phi^W,0,\cdots,0)$ where $\phi^W \in \CS(\RU(V)(F))$ and we consider the zero function for other unitary groups, 
then we call $\phi'$ {\em purely matches} with $\phi^W$. 

For $f' \in \CS(G'(F))$ and $f \in \CS(G_W(F))$, we call $f'$ {\em purely matches} with $f$ if $\phi_{f'}$ purely matches with $\phi_f$. Here,
\[\phi_{f'}(\gamma) = \int_{\GL_n(E) \times \GL_{n+1}(F)} f'(h_1,h_1gh_2)\eta'(\det gh_2)^n dh_1dh_2, \quad \gamma = g\bar{g}^{-1}\]
where $\eta': E^\times \ra \BC^\times$ is an extension of $\eta$ and
\[\phi_f(g) = \int_{H(F)} f(h,hg)dh.\]

\begin{thm}
   We have the following basic results.
   \begin{itemize}
	   \item (The existence of smooth matching \cite{Zha14,Xue19b}) 
		   If $F$ is a $p$-adic field, then for any $\phi'$, there exists $(\phi^W)_W$ matching with $\phi'$ and vice versa.
	    If $F$ is archimedean, then there is a dense subset of $\CS(G'(F))$ such that for any $\phi'$ in this subset, there 
	    exists $(\phi^W)_W$ matching with $\phi'$ and vice versa. 
    \item (Fundamental lemma \cite{Yun11, BP21,Les23}) 
		   Assume $F$ is $p$-adic, $E/F$ is unramified and $W$ is the split Hermitian space of rank $n$ with respect to $E/F$. Denote by
		   \[\mathrm{bc}: \CH(G'(F)) \lra \CH(G_W(F))\]
		   the homomorphism between spherical Hecke algebras given by the base change lifting from $G_W$ to $G'$. 
		   Then for any $f' \in \CH(G'(F))$, $f'$ is purely matching with $\mathrm{bc}(f')$. 
	   \item (The existence of Gaussian functions \cite[Proposition 4.11]{BPLZZ}) Assume $F = \BR$ and $W$ has signature $(n,0)$. There exists
		   a function $f'$ in $\CS(G'(F))$ purely matching with the constant function $1 \in \CS(G_W(F))$. Such a $f'$ is
		   called a Gaussian function.
   \end{itemize}
\end{thm}

We turn to the global situation so that $F$ is a totally real number field.

\begin{lem}\label{lem-disjoint}
	Let $U$ be an open compact subgroup of $G(\BA_f)$. Let $f \in \CS_U$ be regular supported. Then
	the two cycles $R(f)Y_U$ and $Y_U$ are disjoint.
\end{lem}
\begin{proof}
	We need to check that for any $g \in G(\BA_f)$, if there exist $\gamma \in G(F)$ and $h_i \in H(\BA)$, $i=1,2$ with
	\[\gamma h_{1,\infty} \in h_{2,\infty} U_\infty, \quad \gamma h_{1,f}g \in h_{2,f} U\]
	then $f(g) = 0$. Let $\ell\subset W_{v_0}$ be the negative line defining the base point.
For $k=(k_W,k_V)\in U_{v_0}$, the element $k_W^{-1}k_V$ preserves
$\ell$. Since $u\in\ell^\perp$, all the vectors
$(k_W^{-1}k_V)^j u$ lie in $\ell^\perp$, so $u$ is not cyclic and
$k$ is not regular. Therefore, the condition
	on the archimedean places implies that $\gamma$ is not regular. This is equivalent to that $\gamma^{-1}$ is not regular.
	The condition on the nonarchimedean places implies that
	\[f(g) = f(h_{1,f}^{-1} \gamma^{-1} h_{2,f}) = 0\]
	as the support of $f$ is contained in the regular locus.
\end{proof}

Let $S$ be a finite set of ramified $p$-adic places of $F$ containing $v_1$ and $v_1'$ such that for any finite place 
$v \not \in S$, $E_v/F_v$ is unramified and $W_v$ is split. 
By the above lemma, we may consider $\CS^0_S$ the subspace of $\CS_S$ consisting with $f = \otimes_{v \in S} f_v$ such that
$f_{v_1}$ is regular supported. Let $f'_S = \otimes_{v \in S} f'_v \in \CS^{',0}_S$
and $f_S = \otimes_{v \in S} f_v \in \CS^0_{S}$ be purely matching to each other. Let $f'_\infty = \otimes_{v|\infty} f'_v$
with $f'_v \in \CS'_v$ a Gaussian function for each $v$. Denote by $\CH^{'(S)} = \CH\left( G'(\BA^{(S)}) \right)$ the spherical
Hecke algebra of $G'$ outside $S$ and similarly $\CH^{(S)} = \CH\left( G(\BA^{(S)}) \right)$ the spherical Hecke algebra of
$G$ outside $S$. Then there is a base change morphism
\[\mathrm{bc}: \CH^{'(S)} \lra \CH^{(S)}.\]

Let $\mathcal W(v_0)$ be the set of isometry classes of Hermitian
spaces $W'$ over $E$ such that $W'_v\simeq W_v$ for every
$v\ne v_0$. For $W'\in\mathcal W(v_0)$, put
$H_{W'}=\RU(W')$ and $G_{W'}=\RU(W')\times\RU(W'\oplus Eu)$.
The finite localizations identify the spherical Hecke algebras
of these groups $G_{W'}$ outside $S$ with $\CH^{(S)}$.

Denote by $\CH^{'(S),*,\coh}$ the subspace of $\CH^{'(S),*}$
spanned by the distributions $J\circ\mathrm{bc}$, where
$W'$ runs over $\mathcal W(v_0)$ and $J$ is an
$(H_{W'},H_{W'})$-coherent distribution for $G_{W'}$ in the
sense of Definition~\ref{defn-coherent}.

Consider the general linear group side.  For any $f' = \otimes_v f'_v \in \CS'_0$ of pure tensor, denote by
$\phi' = \phi_{f'} \in \CS(S_{n+1}(\BA))$ the corresponding Schwartz function on $S_{n+1}(\BA)$. We assume 
that $\phi'$ is of type $W$ in the sense that 
for each $v\ne v_0$,  $\phi'_v$ purely matches a
Schwartz function on $\RU(V)(F_v)$ with $V = W \oplus Eu$ while at $v_0$, $\phi'_{v_0}$
is the descent of the Gaussian function $f'_{v_0}$ fixed above.

Following \cite[Proposition 3.6]{Zha12}, we consider
\[I'_{v_0}(f') = \sum_{W'} \sum_{\gamma} \CO'(\gamma,\phi'_{v_0})\CO\left(\gamma,\phi^{'(v_0)}\right).\]
Here, 
\begin{itemize}
\item $W'$ runs over Hermitian spaces with respect to $E/F$ of rank $n$ such that $W'_v \cong W_v$ for any $v \not= v_0$. 
\item $\gamma \in \GL_n(F) \bs\bs S_{n+1}(F)^\reg$ of type $W'$. 
\item the derivative of orbital integral
	\[\CO'(\gamma,\phi'_{v_0}) = \int_{\GL_n(F_{v_0})} \phi_{v_0}'(\gamma \circ h)\log|h|_{v_0}\eta_{v_0}(h)dh.\]
\end{itemize}

By the product formula for Hermitian discriminants, $W'_{v_0}$
has signature $(n-p,p)$ with $p$ odd. Hence
$\CO(\gamma,\phi'_{v_0})=0$ by the Gaussian transfer property,
and the summand is independent of the rational representative
of $\gamma$.

Consider the following distribution on $\CH^{'(S)}$ 
\begin{equation}\label{equ-I'}
I'_{v_0}\left( f^{'(S)} \right) = I_{v_0}'\left( f_\infty' \otimes f'_S \otimes f^{'(S)} \right), \quad f^{'(S)} \in \CH^{'(S)}.
\end{equation}
We shall view $I'_{v_0}$ as an element in $\CH^{'(S),*}/\CH^{'(S),*,\coh}$.

Since $W\in\mathcal W(v_0)$, pulling back the height distribution
under $\mathrm{bc}$ gives a class in
$\CH^{'(S),*}/\CH^{'(S),*,\coh}$, that is
\begin{equation}\label{equ-H}
H_{v_0}\left(f^{'(S)}\right)
=
H_{v_0}\left(f_S\otimes\mathrm{bc}\left(f^{'(S)}\right)\right).
\end{equation}

\begin{conj}[Semi-global comparison]\label{ggp-semi} 
Let $E$ be a totally imaginary quadratic field extension of $F$. Let $S$ be a finite set of ramified $p$-adic places.
Let $f'_S = \otimes_{v \in S} f'_v \in \CS^{',0}_S$ and $f_S = \otimes_{v \in S} f_v \in \CS^{0}_{S}$ be purely matching.
Let $f'_\infty$ be a Gaussian function. Then for an archimedean
place $v_0$,
\[I'_{v_0} = H_{v_0}\]
as elements in $\CH^{'(S),*}/\CH^{'(S),*,\coh}$.
\end{conj}

We now consider the unitary group side. Denote by $U_{v_0}$ the maximal compact subgroup of $G(F_{v_0})$. 
By Theorem \ref{thm-RTF-geo}, there exists a smooth function $m_{v_0}$ on $(G(F_{v_0})- U_{v_0})$ which has compact support on $G(F_{v_0})$ 
such that modulo $\CH^{'(S),*,\coh}$
\[H_{v_0}(f^{'(S)}) = \sum_{\gamma \in H(F) \bs G(F)/H(F)} 
\CO\left( \gamma, m_{v_0} \otimes (1_\infty^{(v_0)} \otimes f_S) \otimes \mathrm{bc}(f^{'(S)}) \right), \quad f^{'(S)} \in \CH^{'(S)}.\]
Here, $1_\infty^{(v_0)}$ denotes the constant function with value $1$ on the compact 
unitary group $\prod_{v|\infty, v \not= v_0} G(F_v)$.

Denote by 
\[\phi_{v_0}(g) = \phi_{m_{v_0}}(g) = \int_{H(F_{v_0})} m_{v_0}(h,hg)dh.\]
Then $\phi_{v_0}$ is a smooth function on $H(F_{v_0}) \bs (G(F_{v_0}) - H(F_{v_0}) U_{v_0})$ with compact support on $H(F_{v_0}) \bs G(F_{v_0})$.

The semi-global comparison is reduced to the following local one.

\begin{conj}[Local comparison]\label{ggp-local}
Let $\phi'_{v_0}$ be the Schwartz function associated
with a Gaussian function $f'_{v_0}$.
Fix a section
\[
  \sigma: Q^\reg(F_{v_0}) \ra S_{n+1}^\reg(F_{v_0})
\]
of the quotient map $\inv$.
Consider the following function on $Q^\reg(F_{v_0})$
\[
  \CO'(x,\phi'_{v_0})
  =\Omega_{v_0}(\sigma(x))
  \CO'(\sigma(x),\phi'_{v_0}).
\]
Then the following assertions hold.
\begin{itemize}
  \item There exist a multiplicity function $m_{v_0}$
  satisfying Theorem~\ref{thm-RTF-geo} and a function
  $h_{v_0,1}\in\CS(G(F_{v_0}))$ such that
  \[
    \CO(x,\phi_{v_0})-\CO'(x,\phi'_{v_0})
    =\CO(x,h_{v_0,1})
  \]
  for every regular invariant $x$ of type $(n-1,1)$.
  Here, $\phi_{v_0}$ is the function associated with
  $i\pi m_{v_0}$, that is,
  \[
    \phi_{v_0}(g)
    =i\pi\int_{H(F_{v_0})}m_{v_0}(h,hg)\,dh,
  \]
  and $\CO(x,\phi_{v_0})=\CO(\delta,\phi_{v_0})$
  for $\inv(\delta)=x$.

  \item For each odd $p$ with $3\leqslant p\leqslant n$,
  let $W_p$ be a Hermitian space of signature $(n-p,p)$
  over $\BC/\BR$.
  There exists $h_{v_0,p}\in\CS(G_{W_p}(F_{v_0}))$
  such that
  \[
    \CO'(x,\phi'_{v_0})=\CO(x,h_{v_0,p})
  \]
  for every regular invariant $x$ of type $(n-p,p)$.
\end{itemize}
\end{conj}

\begin{prop}
Conjecture~\ref{ggp-local} implies Conjecture~\ref{ggp-semi}.
\end{prop}

\begin{proof}
Fix the matching data away from $v_0$ and let $f^{'(S)}$ vary.
By Theorem~\ref{thm-RTF-geo}, the height distribution is given,
modulo a period-coherent distribution for $G_W$, by the orbital
sum with archimedean factor $m_{v_0}$. Match the orbital integrals
away from $v_0$ in this sum and in \eqref{equ-I'}.

For an invariant of type $(n-1,1)$ at $v_0$, the corresponding
global Hermitian space is $W$. By the first part of
Conjecture~\ref{ggp-local}, subtraction leaves the orbital
integral of $h_{v_0,1}$. For each other signature $(n-p,p)$
that occurs, the second part leaves the negative of the orbital
integral of $h_{v_0,p}$ on the corresponding group $G_{W'}$.
There are only finitely many such $W'$, since the localizations
away from $v_0$ are fixed and the signature at $v_0$ determines
the remaining localization.

For each $W'$, regular support at $v_1$ identifies the resulting
orbital sum with the double $H_{W'}$-period of a smooth
automorphic kernel. The automorphic quotients are compact.
Integrating the spectral expansion of the smooth kernel gives
an absolutely summable expansion in spherical Hecke characters,
and a nonzero coefficient requires a nonzero $H_{W'}$-period.
Thus each correction is the pullback under $\mathrm{bc}$ of a
period-coherent distribution for $G_{W'}$. It follows that
\[
 H_{v_0}-I'_{v_0}\in\CH^{'(S),*,\coh},
\]
as asserted.
\end{proof}

\bibliographystyle{plain}
\bibliography{reference}

\end{document}